\documentclass[11pt,a4paper]{article}

\usepackage[margin=1in]{geometry}
\usepackage{amsmath,amssymb,amsthm,bm}
\usepackage{booktabs,graphicx,multirow,array}
\usepackage{epstopdf}
\usepackage{algorithm}
\usepackage{algpseudocode}
\usepackage{color}
\usepackage{float}

\newtheorem{theorem}{Theorem}
\newtheorem{lemma}{Lemma}
\newtheorem{proposition}{Proposition}

\newtheorem{remark}{Remark}
\newtheorem{definition}{Definition}

\newcommand{\M}{\mathcal M}
\newcommand{\T}{\mathcal T}
\newcommand{\ip}[2]{\left\langle #1,#2\right\rangle}
\newcommand{\norm}[1]{\lVert #1\rVert}
\newcommand{\conv}{\operatorname{conv}}
\newcommand{\grad}{\operatorname{grad}}

\DeclareMathOperator{\argmin}{argmin}

\title{A Barzilai-Borwein Conjugate Gradient Method for Multiobjective Optimization on Riemannian Manifolds}

\author{Kaiping Liu\footnote{School of Mathematics and Statistics, Southwest
University, Chongqing, 400715, China, E-mail: kaipliu@163.com.}, \, Jiawei Chen\footnote{Corresponding author, School of Mathematics and Statistics, Southwest
University, Chongqing, 400715, China, E-mail: j.w.chen713@163.com.}, \,Yibing Lv\footnote{School of Information and Mathematics, Yangtze University, Jingzhou 434023, China,  E-mail: Yibinglv@yangtzeu.edu.cn.},\, Shaofang Song\footnote{School of Mathematics and Statistics, Southwest
University, Chongqing, 400715, China,  E-mail: ssf731713505@163.com.},\,
Jen-Chih Yao\footnote{Research Center for Interneural Computing, China Medical University, Taichung 40447, Taiwan, E-mail: yaojc@mail.cmu.edu.tw.}}
\date{}

\begin{document}

\maketitle

\begin{abstract}
In this paper, we develop a general Barzilai--Borwein
(BB) conjugate gradient framework for multiobjective
optimization on Riemannian manifolds.
Componentwise BB scaling is incorporated into the
direction-finding subproblem to alleviate the
potential imbalance among objective functions.
An adaptive scalar regularization mechanism is
introduced to construct conjugate gradient parameters,
leading to four variants associated with the
Hestenes--Stiefel, Polak--Ribi\`ere--Polyak,
Fletcher--Reeves, and Dai--Yuan parameters.
The search directions satisfy the sufficient
descent condition.
The  convergence of the proposed methods is
established, and a worst-case iteration complexity
bound of $\mathcal{O}(\varepsilon^{-2})$ is derived.
Furthermore, the influence of the algorithmic parameters
is investigated by sensitivity analysis.
Numerical experiments on sphere and Stiefel manifolds
illustrate the effectiveness of the proposed methods
and demonstrate the  benefits of
componentwise BB scaling and regularized conjugate
directions, particularly for ill-conditioned problems.
\end{abstract}


\section{Introduction}
\label{sec:introduction}

Optimization on Riemannian manifolds has attracted
considerable attention owing to its applications in
numerical linear algebra, low-rank matrix optimization,
signal processing, computer vision, and machine learning, see \cite{Cambier2016, Chen2021, Hosseini2020, Sato2021, Vandereycken2013, Zhang2018}.
In many such applications, the feasible set naturally
possesses a smooth manifold structure.
Exploiting this geometric structure allows certain
constrained optimization problems to be reformulated
as unconstrained optimization problems on manifolds,
thereby motivating the development of manifold
optimization methods \cite{Absil2008,Boumal2023}.

Multiobjective optimization concerns the simultaneous
minimization of several potentially conflicting objective
functions  \cite{Jahn2004}.
Unlike scalar optimization, a single point generally
does not minimize all objective functions simultaneously.
Instead, Pareto optimal solutions characterize different trade-offs
 among the objectives.
Although scalarization  \cite{g68} is a classical  approach
to multiobjective optimization, descent methods provide
an alternative that does not require preference weights
to be prescribed in advance.
Typical descent methods include steepest descent \cite{FliegeSvaiter2000, Drummond2005}, nonlinear conjugate gradient \cite{LucambioPrudente2018}, proximal point \cite{b05},
Newton \cite{FliegeGranaSvaiter2009}, and quasi-Newton methods \cite{q11, p14}.
Several classical multiobjective optimization methods
have been extended to Riemannian manifolds.
Bento et al.~\cite{BentoFerreiraOliveira2012}
developed a Riemannian multiobjective steepest descent
method with an Armijo-type line search.
Subgradient and proximal point methods were subsequently
investigated in
\cite{BentoCruzNeto2013, BentoFerreiraPereira2018}.

Among first-order optimization methods, nonlinear
conjugate gradient methods are particularly attractive
because of their low storage requirements and effective use of information from previous iterations.
For scalar optimization, their development dates back
to Fletcher and Reeves~\cite{FletcherReeves1964}.
Various extensions to Riemannian manifolds have been
studied in
\cite{Absil2008, Sato2016, Sato2022, SatoIwai2015}.
More recently, Najafi and Hajarian
\cite{NajafiHajarian2023}
developed multiobjective conjugate gradient methods
on Riemannian manifolds.
Chen et al.~\cite{ChenFukudaSato2025}
further investigated Riemannian vector conjugate
gradient methods and considered six choices of the conjugate parameter. Liu and Chen \cite{lc2026} established a new hybrid conjugate gradient method for multiobjective optimization on Riemannian manifolds.
Despite these advances, two issues merit further research.
First, the multiobjective steepest
descent direction is constructed using the gradients
of the objective functions without individual
scaling.
Since different objective functions may exhibit
different local scaling properties, it is natural
to incorporate componentwise Barzilai--Borwein
scaling into the direction-finding subproblem.
Second, the descent and convergence properties of
existing conjugate gradient methods often depend
on the particular choice of the conjugate gradient
parameter.
Consequently, different parameters may require
different analytical arguments, e.g., the restart mechanism for search direction property or additional
restrictions on the line search.

The Barzilai--Borwein (BB) method~\cite{BB}
provides an efficient mechanism for incorporating
secant information into gradient methods.
Dai et al.~\cite{DaiHuangLiu2019}
developed a family of spectral gradient methods
based on convex combinations of the long and
short BB step sizes, thereby providing greater
flexibility in step size selection.
For multiobjective optimization,
Chen et al.~\cite{ChenTangYang2023}
proposed a BB descent method that dynamically
adjusts the gradient values of individual
objective functions in the direction-finding
subproblem to alleviate the imbalance among
objective functions.
Subsequently, Chen et al.~\cite{ChenTangYang2025}
developed a subspace minimization BB method for
multiobjective optimization in Euclidean spaces.
Their method constructs a search direction by
solving a preconditioned BB subproblem over a
two-dimensional subspace spanned by the current
BB descent direction and the previous search
direction.
More recently, Chen et al.~\cite{ChenChenTangYang2026}
incorporated preconditioning techniques into BB
methods to improve their numerical performance
on ill-conditioned multiobjective optimization
problems.
In the Riemannian setting, Xing et al.%
~\cite{XingChenTang2026} proposed a class of
generalized BB methods for single-objective
optimization by extending total least squares-based
BB step sizes to Riemannian manifolds.
These developments motivate the investigation
of how componentwise BB scaling and conjugate
gradient techniques can be effectively combined
for multiobjective optimization on Riemannian
manifolds.

Motivated by the above works, we incorporate
componentwise BB scaling into the direction-finding
subproblem of Riemannian multiobjective conjugate
gradient methods.
For each objective function, an individual scaling
parameter is determined by combining two classical
BB scaling formulas, hence accounting for the
different local scaling properties of the
objective functions.
Furthermore, instead of designing and analyzing
each conjugate gradient parameter separately,
we introduce a general scalar regularization
mechanism.
This mechanism transforms an  existing  nonnegative conjugate
gradient parameter into a new parameter that controls
both the contribution of the historical direction
to the steepest descent direction and its
relative magnitude.

The main contributions of this paper are as follows.

\begin{itemize}

\item
We develop a componentwise BB scaling strategy
for Riemannian multiobjective optimization.
A convex combination of two BB scaling parameters
provides a flexible mechanism for incorporating
 secant information into the
direction-finding subproblem.

\item
We introduce an adaptive scalar regularization
model that supports arbitrary nonnegative
conjugate gradient parameters.
Four specific instances associated with the
Hestenes--Stiefel (HS), Polak--Ribi\`ere--Polyak (PRP),
Fletcher--Reeves (FR), and Dai--Yuan (DY) parameters are developed.
The resulting search directions automatically
satisfy sufficient descent and a relative
direction bound.
Under suitable assumptions, we establish the
existence of weak Wolfe step sizes, convergence, and an
$\mathcal{O}(\varepsilon^{-2})$ iteration
complexity bound.

\item
We conduct numerical experiments on sphere and
Stiefel manifolds to discuss the performance
of the four proposed methods.
We examine separately
the effects of componentwise BB scaling and the
incorporation of regularized conjugate directions.

\end{itemize}

The remainder of this paper is organized as follows.
Section~\ref{sec:preliminaries} introduces the
necessary notation and preliminary results.
Section~\ref{sec:framework} presents the general
BB conjugate gradient framework.
Section~\ref{sec:convergence} establishes its
convergence properties and iteration complexity.
Section~\ref{sec:sensitivity} investigates parameter
sensitivity.
Numerical results are reported in
Section~\ref{sec:numerical}.
Finally, Section~\ref{sec:conclusion} concludes
the paper.

\section{Preliminaries}
\label{sec:preliminaries}

Let
 $\mathbb{R}_{+}^{m} $
and $\mathbb{R}_{++}^{m} $ be respectively the non-negative and positive orthants of an $m$-dimensional Euclidean space $\mathbb{R}^{m} $ with the norm $\|\cdot\|$.
Let $\M$ be a finite-dimensional Riemannian manifold.
We consider the multiobjective optimization problem
\begin{equation}
\label{prob}
\min_{x\in\M}
F(x)=(f_1(x),\ldots,f_m(x)),
\end{equation}
where each $f_i:\M\to\mathbb{R}$ is continuously
differentiable.

For $a,b\in\mathbb{R}^m$,  the partial
order $a \preceq b$ if and only if $b-a \in \mathbb{R}_+^m$. Similarly, the partial
order $a \prec b$ if and only if $b-a \in \mathbb{R}_{++}^m$. For any $c\in\mathbb R$, define $[c]_+:=\max\{c,0\}$.
For $x\in\M$, let $T_x\M$ denote the tangent space
at $x$.
The Riemannian metric and its induced norm are
denoted by $\ip{\cdot}{\cdot}_x$ and
$\norm{\cdot}_x$, respectively.

We now recall some useful definitions on Riemannian manifolds.

\begin{definition}{\rm \cite{Absil2008}}
Let $f:\mathcal{M}\to\mathcal{N}$ be a smooth
mapping between two manifolds $\mathcal{M}$ and $\mathcal{N}$.
The differential of $f$ at $x\in\mathcal{M}$
is the linear mapping
\[
Df(x):T_x\mathcal{M}\to T_{f(x)}\mathcal{N}
\]
induced by $f$.
\end{definition}

\begin{definition}\label{gra} {\rm \cite{Absil2008}}
Let the real-valued function $h:\mathcal{M}\rightarrow \mathbb{R}$ be smooth. The gradient $\grad h(x) \in T_x \mathcal{M}$ is called the Riemannian gradient of $h$ at $x \in \mathcal{M}$ if and only if
$$D h(x)[p]=\langle\grad  h(x),p\rangle_x, p\in T_x \mathcal{M},$$
where $D h(x)$ is the differential of $h$ at $x \in \mathcal{M}$.
\end{definition}

\begin{definition}{\rm\cite{Absil2008}} The tangent bundle of a smooth manifold $\mathcal{M}$ is the union of all tangent spaces of $\mathcal{M}$, i.e., $T\mathcal{M}:=\cup_{x \in \mathcal{M}}T_x \mathcal{M}$.
\end{definition}

\begin{definition} {\rm \cite{Absil2008}} \label{retr}
A smooth mapping from the tangent bundle $T\mathcal{M}$ to $\mathcal{M}$ is called a retraction $R$ on a manifold $\mathcal{M}$ if and only if the following conditions hold:
\begin{enumerate}
  \item[{\rm (i)}]
 $R_x(0)=x$ for all $x \in \mathcal{M}$, where $0$ is the zero element in $T_x\mathcal{M}$;

 \item[{\rm (ii)}] $DR_x(0)=Id_{T_x\mathcal{M}}$ for all $x \in \mathcal{M}$, where $R_x$ denotes the restriction of $R$ to $T_x\mathcal{M}$, $DR_x(0)$ is the differential of $R_x$ at $0$, and $Id_{T_x\mathcal{M}}$ is the identity mapping, which implies that $DR_x(0)$ is the identity mapping on $T_x\mathcal{M}$, i.e., $DR_x(0)[d]=d$, for all $d \in T_x\mathcal{M}$.
\end{enumerate}
\end{definition}

\begin{definition}{\rm \cite{Absil2008}} \label{tran}
Let $T\mathcal{M}\oplus T\mathcal{M}$ be the Whitney sum, denoted by
$$T\mathcal{M}\oplus T\mathcal{M}=\{(v,d):v,d \in T_x\mathcal{M}, x \in \mathcal{M}\}. $$
A smooth mapping
$\mathcal{T}: T\mathcal{M}\oplus T\mathcal{M}\rightarrow T\mathcal{M}~\left((v,d)\mapsto \mathcal{T}_v(d)\right)$
is called a vector transport on a manifold $\mathcal{M}$ if and only if for all $x \in \mathcal{M}$ and $v,d,z\in T_x\mathcal{M}$,
the following conditions hold:
\begin{enumerate}
  \item[{\rm (i)}]
 There exists a retraction $R$ such that $\mathcal{T}_v(d) \in T_{R_x(v)}\mathcal{M}$;

 \item[{\rm (ii)}]
        $\mathcal{T}_0(d)=d$;

 \item[{\rm (iii)}]
     $\mathcal{T}_v(\alpha d+\beta z)=\alpha\mathcal{T}_v( d)+\beta\mathcal{T}_v(z)$ for all $\alpha,\beta\in \mathbb{R}$.
\end{enumerate}
\end{definition}
Throughout this paper, we employ the vector
transport induced by the differentiated
retraction, defined by
\begin{equation*}
\label{eq:diff_transport}
\mathcal{T}_v(d)=DR_x(v)[d],
\quad v,d\in T_x\M.
\end{equation*}

Next, we recall the definition of a Pareto critical point for problem \eqref{prob}. For simplicity, we write for all $i\in\{1,\ldots,m\}$,
$g_i(x)=\grad f_i(x)$ in this paper.

\begin{definition}{\rm \cite{NajafiHajarian2023}}
A point $x^*\in\M$ is called Pareto critical
if there exists no direction $v\in T_{x^*}\M$
such that
\[
\ip{g_i(x^*)}{v}_{x^*}<0,
\quad i=1,\ldots,m.
\]
\end{definition}
Equivalently, $x^*$ is a Pareto critical point if and
only if
$0\in\conv\{g_1(x^*),\ldots,g_m(x^*)\}$.

For $x\in\M$ and $v\in T_x\M$, define
\begin{equation*}
\label{eq:psi}
\psi_x(v)
=
\max_{1\leq i\leq m}
\ip{g_i(x)}{v}_x.
\end{equation*}
Then,
$d\in T_x \mathcal{M}$ is a descent direction for $F$ at $x$ if and only if $\psi_x(d)<0$.

Next, we introduce the function
\begin{equation}
\label{eq:scaled_psi}
\psi_{x,\alpha}(v)
=
\max_{1\leq i\leq m}
\left\langle\frac{g_i(x)}{\alpha_i},v\right\rangle_x,
\end{equation}
where
\begin{equation}\label{eq:scale_bounds}
0<\alpha_{\min}\leq\alpha_i \leq\alpha_{\max}, \,\,\,\,\, i=1,\ldots,m
\end{equation}
are used to rescale the gradients.
Let $C_{x,\alpha}=\conv\left\{\frac{g_i(x)}{\alpha_i}:i=1,\ldots,m\right\}$.
Then, \eqref{eq:scaled_psi} is equivalent to
  $\psi_{x,\alpha}(v) = \max_{w\in C_{x,\alpha}}\ip{w}{v}_x$.
Since $\psi_{x,\alpha}(\cdot)$ is the pointwise
maximum of finitely many linear functions,
it is sublinear. In particular, one has
\begin{equation}
\label{sub:sum}
\psi_{x,\alpha}(y+z)
\leq
\psi_{x,\alpha}(y)+\psi_{x,\alpha}(z),
\quad \forall\,y,z\in T_x\M.
\end{equation}

The BB descent direction is defined by
\begin{equation}
\label{sd}
s(x;\alpha)
=
\argmin_{v\in T_x\M}
\left\{
\psi_{x,\alpha}(v)
+\frac12\norm{v}_x^2
\right\}.
\end{equation}
Then, the direction $s(x;\alpha)$ can be
equivalently characterized by
\begin{equation}
\label{eq:convex_hull_sd}
-s(x;\alpha)
=
\argmin_{w\in C_{x,\alpha}}
\frac12\norm{w}_x^2.
\end{equation}
It follows that
\begin{equation}
\label{eq:min_norm}
\norm{s(x;\alpha)}_x
=
\min_{\lambda\in\Delta_m}
\left\|
\sum_{i=1}^m
\lambda_i\frac{g_i(x)}{\alpha_i}
\right\|_x,
\end{equation}
where
$\Delta_m=\left\{\lambda\in\mathbb{R}_+^m: \sum_{i=1}^m\lambda_i=1\right\}$.
When $\alpha=e$, where $e$ denotes the vector
of ones, \eqref{sd} reduces to the multiobjective
steepest descent subproblem.

We use the unscaled stationarity measure
\begin{equation}
\label{eq:stationarity}
\theta(x)=\norm{s(x;e)}_x.
\end{equation}

The following lemma summarizes the properties
of the BB descent direction.

\begin{lemma}
\label{lem:sd}
For any $x\in\M$ and positive scale vector
$\alpha$ satisfying \eqref{eq:scale_bounds},
the following assertions hold:

\begin{enumerate}
\item[\rm(i)]
The subproblem \eqref{sd} admits a unique
minimizer $s=s(x;\alpha)$, satisfying
   $\psi_{x,\alpha}(s) =-\norm{s}_x^2$.

\item[\rm (ii)]
$x$ is a critical point of \eqref{prob} if and
only if the direction $s(x;\alpha)=0$.

\item[\rm (iii)]
The unscaled stationarity measure
satisfies
\begin{equation}
\label{res}
\alpha_{\min}\norm{s(x;\alpha)}_x
\leq
\theta(x)
\leq
\alpha_{\max}\norm{s(x;\alpha)}_x.
\end{equation}

\item[\rm (iv)]
The function $\theta:\M\to\mathbb{R}$ is
continuous.

\end{enumerate}
\end{lemma}

\begin{proof}
For fixed $x$ and $\alpha$, the objective
function of \eqref{sd} is continuous and
strongly convex. It follows that \eqref{sd} admits a unique minimizer, denoted by $s$.
Let
\[
I(s)
=
\left\{
i:
\ip{\frac{g_i(x)}{\alpha_i}}{s}_x
=
\psi_{x,\alpha}(s)
\right\}.
\]
By the first-order optimality condition for
\eqref{sd}, we have
\[
0\in
s+\conv\left\{\frac{g_i(x)}{\alpha_i}:i\in I(s)\right\}.
\]
Hence, there exist coefficients $\lambda_i\geq0$
such that
$\sum_{i=1}^m\lambda_i=1$,
$\lambda_i=0$
for $i\notin I(s)$,
and
\begin{equation}
\label{eq:sd_optimality}
-s=\sum_{i=1}^m\lambda_i \frac{g_i(x)}{\alpha_i}.
\end{equation}
Taking the inner product of
\eqref{eq:sd_optimality} with $s$ gives
\[
-\norm{s}_x^2
=
\sum_{i=1}^m\lambda_i\ip{\frac{g_i(x)}{\alpha_i}}{s}_x
=
\psi_{x,\alpha}(s),
\]
which proves (i).

(ii) By \eqref{eq:convex_hull_sd}, $s=0$
if and only if $0\in C_{x,\alpha}$.
Since all scaling parameters are positive,
this is equivalent to
\[
0\in\conv\{g_1(x),\ldots,g_m(x)\},
\]
which characterizes Pareto criticality.

(iii) By \eqref{eq:convex_hull_sd}, there exists
$\lambda\in\Delta_m$ such that
$-s(x;\alpha)
=\sum_{i=1}^m \lambda_i\frac{g_i(x)}{\alpha_i}$.
Define
$\widehat{\lambda}_i=\frac{\lambda_i/\alpha_i}{\sum_{j=1}^m\lambda_j/\alpha_j}$.
Since $\widehat{\lambda}\in\Delta_m$,
\eqref{eq:min_norm} with unit scales gives
\[
\begin{aligned}
\theta(x)
&\leq
\left\|
\sum_{i=1}^m
\widehat{\lambda}_i g_i(x)
\right\|_x
=
\frac{\norm{s(x;\alpha)}_x}
{\sum_{i=1}^m\lambda_i/\alpha_i}
\leq
\alpha_{\max}\norm{s(x;\alpha)}_x.
\end{aligned}
\]

Conversely, let $\mu\in\Delta_m$ satisfy
        $-s(x;e)=\sum_{i=1}^m\mu_i g_i(x)$.
Setting $\widehat{\mu}_i=\frac{\mu_i\alpha_i}{\sum_{j=1}^m\mu_j\alpha_j}$,
we obtain
\[
\begin{aligned}
\norm{s(x;\alpha)}_x
\leq
\left\|
\sum_{i=1}^m
\widehat{\mu}_i
\frac{g_i(x)}{\alpha_i}
\right\|_x
=
\frac{\theta(x)}
{\sum_{i=1}^m\mu_i\alpha_i}
\leq
\frac{\theta(x)}{\alpha_{\min}}.
\end{aligned}
\]
This proves \eqref{res}.

(iv) The continuity of $\theta$ can be found in \cite[Lemma 4.2]{bn13} and \cite[Lemma 5.1]{BentoFerreiraOliveira2012}.
\end{proof}

\section{General Framework of BB Conjugate Gradient Methods}
\label{sec:framework}

In this section, we first introduce a componentwise
BB scaling strategy.
We then develop a regularization mechanism
for constructing conjugate gradient parameters
and establish the descent properties of the
resulting search directions.

\subsection{Componentwise BB Scaling}
\label{subsec:bb_scaling}

The classical BB method~\cite{BB} exploits
secant information from successive iterates
to construct spectral step sizes without
explicitly computing second-order derivatives.
For multiobjective optimization, the local
scaling properties of different objective
functions may differ substantially.
Therefore, employing a single
parameter for all objectives may not adequately
represent their individual characteristics.

By the componentwise scaling strategy \cite{ChenTangYang2023}
and the Riemannian BB construction \cite{IannazzoPorcelli2018}, we associate
each objective function with an individual
BB scaling parameter.
Suppose that the next iterate is generated by
\[
x_{k+1}=R_{x_k}(t_kd_k),
\]
where $d_k\in T_{x_k}\M$ and $t_k>0$.
For notational simplicity, let
$\mathcal{T}_k=\mathcal{T}_{t_kd_k}$ denote
the differentiated retraction, namely,
\[
\mathcal{T}_k v
=
DR_{x_k}(t_kd_k)[v],
\quad v\in T_{x_k}\M.
\]
Define
\begin{equation}
\label{secant}
\begin{aligned}
z_{k+1}
&=t_k\T_kd_k,\\
y_{i,k}
&=g_i(x_{k+1})-\T_kg_i(x_k),\\
c_{i,k}
&=\ip{z_{k+1}}{y_{i,k}}_{x_{k+1}},
\end{aligned}
\end{equation}
for $i=1,\ldots,m$.

All quantities in \eqref{secant} belong to
the tangent space $T_{x_{k+1}}\M$, or are
computed using the metric at $x_{k+1}$.
For $c_{i,k}>0$, consider the two spectral
scaling parameters
\begin{equation}
\label{eq:BB12}
\alpha_{i,k+1}^{B1}
=
\frac{c_{i,k}}{\norm{z_{k+1}}_{x_{k+1}}^2},
\qquad
\alpha_{i,k+1}^{B2}
=
\frac{\norm{y_{i,k}}_{x_{k+1}}^2}{c_{i,k}}.
\end{equation}
These parameters are the reciprocals of
the two classical BB step sizes.
They can be motivated by the scalar
least-squares models
\[
\min_{a\in\mathbb{R}}
\norm{az_{k+1}-y_{i,k}}_{x_{k+1}}^2
\]
and
\[
\min_{\tau\in\mathbb{R}}
\norm{z_{k+1}-\tau y_{i,k}}_{x_{k+1}}^2,
\]
respectively, with the second scaling
parameter obtained as the reciprocal of
the corresponding minimizer.
By the Cauchy-Schwarz inequality, one has
\[
c_{i,k}^2
\leq
\norm{z_{k+1}}_{x_{k+1}}^2
\norm{y_{i,k}}_{x_{k+1}}^2.
\]
Therefore, for $c_{i,k}>0$,
\begin{equation}
\label{eq:bb_order}
0<
\alpha_{i,k+1}^{B1}
\leq
\alpha_{i,k+1}^{B2}.
\end{equation}
Since the gradients in \eqref{sd} are
divided by the scaling parameters, BB1
produces a relatively large gradient
scaling factor, whereas BB2 produces
a relatively small one.
Dai et al.~\cite{DaiHuangLiu2019}
introduced a family of spectral gradient
methods based on convex combinations of
the two classical BB step sizes.

Inspired by the approach \cite{DaiHuangLiu2019}, we consider
a convex combination of the two BB scaling
parameters, rather than a convex combination
of the step sizes themselves.
This construction interpolates between
the two scaling strategies and provides
a flexible alternative to using either
parameter exclusively.
For $\ell\in[0,1]$, define
\[
\overline{\alpha}_{i,k+1}
=
(1-\ell)\alpha_{i,k+1}^{B1}
+
\ell\alpha_{i,k+1}^{B2}
\]
whenever $c_{i,k}>0$.
It follows from \eqref{eq:bb_order} that
\[
\frac{1}{\alpha_{i,k+1}^{B2}}
\leq
\frac{1}{\overline{\alpha}_{i,k+1}}
\leq
\frac{1}{\alpha_{i,k+1}^{B1}}.
\]
Thus, before safeguarding, the reciprocal
of the combined scaling parameter lies
between the two classical BB step sizes.

Following the safeguarding strategy in
\cite{ChenTangYang2023}, we set
\begin{equation}\label{bb}
\alpha_{i,k+1}=
\begin{cases}
\max\left\{\alpha_{\min},\min\left\{\overline{\alpha}_{i,k+1},\alpha_{\max}\right\}\right\}, & c_{i,k}>0,\\[2mm]
\max\left\{\alpha_{\min},\min\left\{\dfrac{\|y_{i,k}\|_{x_{k+1}}}{\|z_{k+1}\|_{x_{k+1}}},\alpha_{\max}\right\}\right\}, & c_{i,k}<0,\\[2mm]
\alpha_{\min}, & c_{i,k}=0.
\end{cases}
\end{equation}

The nonzero  inner products in the
first two cases ensure that the corresponding
denominators are nonzero.
The choices $\ell=0$ and $\ell=1$ recover
the safeguarded BB1 and BB2 scaling parameters,
respectively, when $c_{i,k}>0$.
By construction, we have
\begin{equation}
\label{eq:BBbounds}
0<\alpha_{\min}
\leq\alpha_{i,k+1}
\leq\alpha_{\max},
\qquad i=1,\ldots,m.
\end{equation}
The convergence analysis developed below
requires only the uniform positive bounds
in \eqref{eq:BBbounds}.
The specific BB construction is intended
to improve numerical performance.

\subsection{Regularization of Conjugate Parameters}
\label{subsec:regularization}

Let
$\alpha_k=(\alpha_{1,k},\ldots,\alpha_{m,k})^T$
and define $s_k=s(x_k;\alpha_k)$.
We consider a conjugate gradient direction
of the form
\begin{equation}
\label{dir}
d_k=
\begin{cases}
s_k, & k=0,\\
s_k+\beta_k\T_{k-1}d_{k-1}, & k\geq1.
\end{cases}
\end{equation}
The main issue is to construct a nonnegative
coefficient $\beta_k$ such that the historical
direction can be incorporated without destroying
the descent properties of $s_k$.

Let $r_k\in[0,+\infty)$ be a  given nonnegative
conjugate gradient parameter.
We introduce the scalar model
\begin{equation}
\label{eq:scalar_regularization}
\min_{b\geq0}
\left\{
\frac12(b-r_k)^2
+
\frac12u_kr_kb^2
\right\},
\end{equation}
where $u_k>0$ is an adaptive regularization
parameter.
The first term in \eqref{eq:scalar_regularization}
measures the deviation from the original parameter,
whereas the second term penalizes excessively
large conjugate corrections.
Its unique minimizer is
\begin{equation}
\label{eq:unified_beta}
\beta_k
=
\frac{r_k}{1+u_kr_k}.
\end{equation}
It follows that for every finite
nonnegative parameter $r_k$,
\begin{equation*}
\label{eq:beta_basic}
0\leq\beta_k\leq r_k,
\quad
\beta_k<\frac{1}{u_k}.
\end{equation*}
When $u_kr_k$ is small, the regularized
coefficient remains close to $r_k$.
When $u_kr_k$ is large, the coefficient is
controlled by the adaptive bound $1/u_k$.
For fixed $u_k>0$, if $r_k \to +\infty$, then $\beta_k \to \frac{1}{u_k}$. Accordingly, we extend \eqref{eq:unified_beta} to an infinite proposal by defining $\beta_k=\frac{1}{u_k}$ whenever $r_k=+\infty$. Therefore,
$\beta_k\leq 1/u_k$ holds for every $r_k\in(0,+\infty]$.

We next construct $u_k$ so that the search
direction satisfies the sufficient descent condition \cite{NajafiHajarian2023}, i.e., there exists a constant $c>0$ such that
\begin{equation*}\label{sufficientd}
\psi_{x,\alpha}(d)
\leq c \psi_{x,\alpha}(s),
\end{equation*}
and a relative direction bound.
For $\gamma\in(0,1)$, if $\beta_k [\psi_{x_k,\alpha_k}(\T_{k-1}d_{k-1})]_+\leq -\gamma \psi_{x_k,\alpha_k}(s_k)$, by the subadditivity and positive homogeneity
of $\psi_{x_k,\alpha_k}$, for $\beta_k\geq0$, we have
\begin{equation*}
\label{eq:motivation_descent}
\begin{aligned}
\psi_{x_k,\alpha_k}(d_k)
\leq \psi_{x_k,\alpha_k}(s_k)+\beta_k\psi_{x_k,\alpha_k}(\T_{k-1}d_{k-1})
\leq (1-\gamma)\psi_{x_k,\alpha_k}(s_k).
\end{aligned}
\end{equation*}
For a prescribed $K>0$, if $\beta_k\norm{\T_{k-1}d_{k-1}}_{x_k}
\leq K \sqrt{-\psi_{x_k,\alpha_k}(s_k)}$, then
$$
\norm{d_k}_{x_k}
\leq
\norm{s_k}_{x_k}
+
\beta_k\norm{\T_{k-1}d_{k-1}}_{x_k}
\leq (1+K)\norm{s_k}_{x_k}.
$$
These observations motivate the choice
\begin{equation}
\label{eq:regularization_u}
u_k
=
\frac{[\psi_{x_k,\alpha_k}(\T_{k-1}d_{k-1})]_+}{\gamma \norm{s_k}_{x_k}^2}
+
\frac{\norm{\T_{k-1}d_{k-1}}_{x_k}}{K\norm{s_k}_{x_k}},
\end{equation}
at every noncritical iterate with $\T_{k-1}d_{k-1}\neq0$.
Combining \eqref{eq:unified_beta} and
\eqref{eq:regularization_u}, we obtain
\begin{equation}
\label{beta}
\beta_k
=
\frac{r_k}{
1+r_k
\left(
\displaystyle\frac{[\psi_{x_k,\alpha_k}(\T_{k-1}d_{k-1})]_+}{\gamma \norm{s_k}_{x_k}^2}
+
\displaystyle\frac{\norm{\T_{k-1}d_{k-1}}_{x_k}}
{K\norm{s_k}_{x_k}}
\right)
}.
\end{equation}
When $\T_{k-1}d_{k-1}=0$, we set $\beta_k=0$, since
the historical correction vanishes regardless
of the coefficient.

The proposed regularization mechanism is
applicable to arbitrary nonnegative conjugate
gradient parameters.
It does not rely on an exact conjugacy
equation or on norm preservation by the
vector transport.

\subsection{Specific Conjugate Gradient Parameters}
\label{subsec:four_parameters}
In this subsection,
we develop four specific spectral instances
of the proposed framework.

Let $h_k$ and $p_k$ denote a nonnegative
numerator and denominator, respectively.
We define the existing conjugate gradient  parameter by
\begin{equation}
\label{eq:proposal}
r_k=
\begin{cases}
0, &h_k=0,\\
h_k/p_k, &h_k>0,\ p_k>0,\\
+\infty, &h_k>0,\ p_k=0.
\end{cases}
\end{equation}
The four choices of $h_k$ and $p_k$ are
summarized in Table~\ref{tab:proposals}, where for $v\in T_{x_k}\M$,
\begin{equation*}\label{eq:PQ}
Q_k(v)=\max_{1\leq i\leq m}\ip{\T_{k-1}g_i(x_{k-1})/\alpha_{i,k}}{v}_{x_k}.
\end{equation*}

\begin{table}[htbp]
\centering
\caption{Four spectral conjugate gradient parameters.}
\label{tab:proposals}
\renewcommand{\arraystretch}{1.3}
\small
\begin{tabular}{lcc}
\toprule
Method & $h_k$ & $p_k$\\
\midrule
BB-HS  & $[Q_k(s_k)-\psi_{x_k,\alpha_k}(s_k)]_+$ & $[\psi_{x_k,\alpha_k}(\T_{k-1}d_{k-1})-\psi_{x_{k-1},\alpha_{k-1}}(d_{k-1})]_+$\\
BB-PRP & $[Q_k(s_k)-\psi_{x_k,\alpha_k}(s_k)]_+$ & $-\psi_{x_{k-1},\alpha_{k-1}}(s_{k-1})$\\
BB-FR  & $-\psi_{x_k,\alpha_k}(s_k)$     & $-\psi_{x_{k-1},\alpha_{k-1}}(s_{k-1})$\\
BB-DY  & $-\psi_{x_k,\alpha_k}(s_k)$     & $[\psi_{x_k,\alpha_k}(\T_{k-1}d_{k-1})-\psi_{x_{k-1},\alpha_{k-1}}(d_{k-1})]_+$\\
\bottomrule
\end{tabular}
\end{table}

Substituting \eqref{eq:proposal} into
\eqref{eq:unified_beta} yields the equivalent
expression
\begin{equation}
\label{eq:beta_stable}
\beta_k=
\begin{cases}
0, &h_k=0,\\
\displaystyle
\frac{h_k}{p_k+u_kh_k},
&h_k>0.
\end{cases}
\end{equation}

This expression avoids the explicit computation
of $r_k=h_k/p_k$, which may be undefined when $p_k=0$.
Therefore, for $\T_{k-1}d_{k-1}\neq0$, the four proposed conjugate
gradient parameters are  given by
\begin{align}
\label{eq:beta_HS}
\beta_k^{\mathrm{BB-HS}}
&=
\frac{[Q_k(s_k)-\psi_{x_k,\alpha_k}(s_k)]_+}
{[\psi_{x_k,\alpha_k}(\T_{k-1}d_{k-1})-\psi_{x_{k-1},\alpha_{k-1}}(d_{k-1})]_++u_k[Q_k(s_k)-\psi_{x_k,\alpha_k}(s_k)]_+},\\[2mm]
\label{eq:beta_PRP}
\beta_k^{\mathrm{BB-PRP}}
&=
\frac{[Q_k(s_k)-\psi_{x_k,\alpha_k}(s_k)]_+}
{-\psi_{x_{k-1},\alpha_{k-1}}(s_{k-1})+u_k[Q_k(s_k)-\psi_{x_k,\alpha_k}(s_k)]_+},\\[2mm]
\label{eq:beta_FR}
\beta_k^{\mathrm{BB-FR}}
&=
\frac{-\psi_{x_k,\alpha_k}(s_k)}
{-\psi_{x_{k-1},\alpha_{k-1}}(s_{k-1})-u_k\psi_{x_k,\alpha_k}(s_k)},\\[2mm]
\label{eq:beta_DY}
\beta_k^{\mathrm{BB-DY}}
&=
\frac{-\psi_{x_k,\alpha_k}(s_k)}
{[\psi_{x_k,\alpha_k}(\T_{k-1}d_{k-1})-\psi_{x_{k-1},\alpha_{k-1}}(d_{k-1})]_+-u_k\psi_{x_k,\alpha_k}(s_k)}.
\end{align}

The zero-numerator convention in
\eqref{eq:beta_stable} applies to all four
expressions.

\begin{remark}
The four parameters in \eqref{eq:beta_HS}--\eqref{eq:beta_DY} are BB-scaled and
regularized extensions of the corresponding
conjugate gradient parameters in \cite{NajafiHajarian2023}. Under unit scaling, they reduce to their
unscaled regularized counterparts.
\end{remark}

\subsection{Sufficient Descent and Direction Bounds}
\label{subsec:descent}
In this subsection, we present the two
fundamental properties of the proposed
search direction, which play an important role in proving the sufficient descent property of
the conjugate gradient direction.

\begin{proposition}
\label{prop:descent}
Let $d_k$ be generated by \eqref{dir}, where
$\beta_k$ is defined by \eqref{beta},
$\gamma\in(0,1)$ and $K>0$.
Suppose that the scaling parameters satisfy
\eqref{eq:BBbounds}. Then,
at every noncritical iterate, the following inequalities hold
\begin{align}
\label{eq:scaled_descent}
\psi_{x_k,\alpha_k}(d_k)
&\leq
-(1-\gamma)\norm{s_k}_{x_k}^2,\\
\label{eq:unscaled_descent}
\psi_{x_k}(d_k)
&\leq
-\eta\norm{s_k}_{x_k}^2,\\
\label{eq:direction_bound}
\norm{d_k}_{x_k}
&\leq
(1+K)\norm{s_k}_{x_k},
\end{align}
where
\begin{equation}\label{eta}
\eta=(1-\gamma)\alpha_{\min}>0.
\end{equation}
\end{proposition}

\begin{proof}
For $k=0$ or $\beta_k=0$, we have $d_k=s_k$.
The assertions follow directly from
Lemma~\ref{lem:sd} and the positivity of
the scaling parameters.

Consider now the case $k\geq1$ and
$\beta_k>0$.
By \eqref{eq:unified_beta} and
\eqref{eq:regularization_u}, we have
   $0<\beta_k\leq\frac{1}{u_k}$.
Consequently, one has
\begin{equation}
\label{eq:beta_slope}
\beta_k[\psi_{x_k,\alpha_k}(\T_{k-1}d_{k-1})]_+
\leq
\frac{[\psi_{x_k,\alpha_k}(\T_{k-1}d_{k-1})]_+}{u_k}
\leq
\gamma \norm{s_k}_{x_k}^2.
\end{equation}
Similarly, we obtain
\begin{equation}
\label{eq:beta_length}
\beta_k\norm{\T_{k-1}d_{k-1}}_{x_k}
\leq
\frac{\norm{\T_{k-1}d_{k-1}}_{x_k}}{u_k}
\leq
K\norm{s_k}_{x_k}.
\end{equation}
Using the subadditivity property \eqref{sub:sum} and positive
homogeneity of $\psi_{x_k,\alpha_k}$, together with
\eqref{eq:beta_slope}, we obtain
\[
\begin{aligned}
\psi_{x_k,\alpha_k}(d_k)
&=
\psi_{x_k,\alpha_k}(s_k+\beta_k\T_{k-1}d_{k-1})\\
&\leq
\psi_{x_k,\alpha_k}(s_k)+\beta_k\psi_{x_k,\alpha_k}(\T_{k-1}d_{k-1})\\
&=
-\norm{s_k}_{x_k}^2+\beta_k\psi_{x_k,\alpha_k}(\T_{k-1}d_{k-1})\\
&\leq
-\norm{s_k}_{x_k}^2+\beta_k[\psi_{x_k,\alpha_k}(\T_{k-1}d_{k-1})]_+\\
&\leq
-(1-\gamma)\norm{s_k}_{x_k}^2.
\end{aligned}
\]
This proves \eqref{eq:scaled_descent}.

For every $i=1,\ldots,m$, we have
\[
\ip{g_i(x_k)/\alpha_{i,k}}{d_k}_{x_k}
\leq
\psi_{x_k,\alpha_k}(d_k)
\leq
-(1-\gamma)\norm{s_k}_{x_k}^2.
\]
Multiplying by the positive constant
$\alpha_{i,k}$ gives
\[
\begin{aligned}
\ip{g_i(x_k)}{d_k}_{x_k}
\leq
-(1-\gamma)\alpha_{i,k}\norm{s_k}_{x_k}^2
\leq
-(1-\gamma)\alpha_{\min}\norm{s_k}_{x_k}^2.
\end{aligned}
\]
Taking the maximum over $i$ proves
\eqref{eq:unscaled_descent}.
By the triangle inequality and
\eqref{eq:beta_length}, we obtain
\begin{align*}
\norm{d_k}_{x_k}
\leq
\norm{s_k}_{x_k}
+\beta_k\norm{\T_{k-1}d_{k-1}}_{x_k}
\leq
\norm{s_k}_{x_k}
+K\norm{s_k}_{x_k}
=
(1+K)\norm{s_k}_{x_k}.
\end{align*}
This implies that  \eqref{eq:direction_bound} is true. The proof is completed.
\end{proof}

\begin{remark}
\label{rem:no_isometry}
The proof of Proposition~\ref{prop:descent}
uses only quantities evaluated in the current
tangent space.
In particular, it does not require an inequality
relating $\norm{\T_{k-1}d_{k-1}}_{x_k}$ to
$\norm{d_{k-1}}_{x_{k-1}}$.
The sufficient descent and direction bounds
are enforced directly through the construction
of the conjugate gradient parameter.
Thus, the restart
procedure is not required to guarantee these
properties.
\end{remark}

\subsection{General BB Conjugate Gradient Method}
\label{subsec:algorithm}
In this subsection, we develop a general framework of BB conjugate
gradient method. It can be deduced by Proposition~\ref{prop:descent}  that
$\psi_{x_k}(d_k)<0$ for a noncritical iterate $x_k$ and the search direction $d_k$.

Following \cite{NajafiHajarian2023}, we choose $t_k>0$ satisfying
\begin{align}
\label{armijo} F(R_{x_k}(t_kd_k))&\preceq F(x_k)+c_1t_k\psi_{x_k}(d_k)e,\\
\label{wolfe} \psi_{R_{x_k}(t_kd_k)}(\mathcal T_kd_k)&\geq c_2\psi_{x_k}(d_k),
\end{align}
where $0<c_1<c_2<1$ and $\mathcal T_kd_k=DR_{x_k}(t_kd_k)[d_k]$ is the differentiated retraction.
The derivative in \eqref{wolfe} is given by
\begin{equation*}
\label{eq:pullback_derivative}
\begin{aligned}
D(f_i\circ R_{x_k})(t d_k)[d_k]
=
\bigl\langle
g_i(R_{x_k}(td_k)),
DR_{x_k}(td_k)[d_k]
\bigr\rangle_{R_{x_k}(td_k)}.
\end{aligned}
\end{equation*}
In particular,
$D(f_i\circ R_{x_k})(0)[d_k]
=\ip{g_i(x_k)}{d_k}_{x_k}$.

\vskip2mm

The proposed general framework of BB conjugate
gradient methods is summarized in
Algorithm~\ref{alg:unified}.

\begin{algorithm}[H]
\caption{General BB conjugate gradient method}
\label{alg:unified}
\begin{algorithmic}[1]

\Require
$x_0\in\M$,
$0<\alpha_{\min}\leq1\leq\alpha_{\max}$,
$\ell\in[0,1]$,
$\gamma\in(0,1)$,
$K>0$,
$0<c_1<c_2<1$,
and $\varepsilon\geq0$.

\State
Set $k=0$ and $\alpha_{i,0}=1$
for $i=1,\ldots,m$.

\While{true}

\State
Compute the unscaled stationarity measure
$\theta(x_k)$ by \eqref{eq:stationarity}.

\If{$\theta(x_k)\leq\varepsilon$}
    \State \Return $x_k$.
\EndIf

\State
Compute $s_k=s(x_k;\alpha_k)$
by solving \eqref{sd}.

\If{$k=0$}
    \State Set $d_k=s_k$.
\Else

    \If{$\T_{k-1}d_{k-1}=0$}
        \State Set $\beta_k=0$.
    \Else
        \State
        Compute $u_k$ by
        \eqref{eq:regularization_u}.
        \State
        Choose $(h_k,p_k)$ from
        Table~\ref{tab:proposals}
        and compute $\beta_k$ by
        \eqref{eq:beta_stable}.
    \EndIf

    \State Set $d_k=s_k+\beta_k\T_{k-1}d_{k-1}$.

\EndIf

\State
Find $t_k>0$ satisfying
\eqref{armijo} and \eqref{wolfe}.

\State
Set $x_{k+1}=R_{x_k}(t_kd_k)$.

\State
Update $\alpha_{i,k+1}$ by \eqref{bb}
for $i=1,\ldots,m$.

\State
Set $k\gets k+1$.

\EndWhile

\end{algorithmic}
\end{algorithm}

\begin{remark}
\begin{enumerate}
  \item[{\rm (i)}] The unscaled stationarity measure is employed
as the termination criterion to ensure that
the stopping condition is independent of
the BB scaling parameters.

  \item[{\rm (ii)}] The algorithm requires the solution of a
scaled direction-finding subproblem.
The construction of the four conjugate
gradient parameters involves only maximum
operations, inner products, and norms in the current tangent space.
No additional optimization subproblem is
required for computing $\beta_k$.
\end{enumerate}
\end{remark}

\section{Convergence Analysis}
\label{sec:convergence}

In this section, we analyze the convergence
properties of Algorithm~\ref{alg:unified}.
We first establish the existence of step sizes
satisfying the weak Wolfe conditions.
We then prove the convergence and derive an
iteration complexity bound.

In this section, the following assumptions
are imposed.

\medskip

\noindent
\textbf{(A1)}
The common initial sublevel set
$\Omega=\left\{x\in\M:F(x)\preceq F(x_0)\right\}$ is compact.

\medskip

\noindent
\textbf{(A2)}
For each $i=1,\ldots,m$,
there exists a constant $L_i>0$ such that
\begin{equation*}\label{smooth}
\left|D(f_i\circ R_x)(t d)[d]-D(f_i\circ R_x)(0)[d] \right| \leq L_it\|d\|_x^2, \, \forall x \in \Omega, d\in T_x\mathcal{M}, t>0.
\end{equation*}

\medskip

We first establish the existence of a
step size satisfying the weak Wolfe
conditions \eqref{armijo} and \eqref{wolfe}.

\begin{lemma}\label{lem:wolfe}
Suppose that Assumption {\rm (A1)} holds.
Let $x_k\in\Omega$ be a non-Pareto critical point,
and  $d_k$ be generated by Algorithm~\ref{alg:unified}.
Then there exists a step size $t_k>0$ satisfying
\eqref{armijo} and \eqref{wolfe}.
\end{lemma}

\begin{proof}
By Proposition~\ref{prop:descent}, $\psi_{x_k}(d_k)<0$.
Define the vector-valued function
\[
\Phi(t)=F(R_{x_k}(td_k))-F(x_k)
-c_1t\psi_{x_k}(d_k)e.
\]
Then, we have $\Phi(0)=0$ and
\begin{align*}
\Phi'(0)
=DF(x_k)[d_k]-c_1\psi_{x_k}(d_k)e
\preceq(1-c_1)\psi_{x_k}(d_k)e
\prec0.
\end{align*}
Hence, $\Phi(t)\prec0$ holds for all sufficiently
small $t>0$.

Suppose, by contradiction, that $\Phi(t)\prec0$
for all $t>0$. Then we obtain
\[
F(R_{x_k}(td_k))
\prec F(x_k)+c_1t\psi_{x_k}(d_k)e
\prec F(x_k)\preceq F(x_0),
\]
which implies that $R_{x_k}(td_k)\in\Omega$
for all $t>0$.
By Assumption {\rm (A1)} and the continuity of $F$,
there exists $\underline F\in\mathbb{R}^m$ such that
  $\underline F\preceq F(R_{x_k}(td_k))\prec F(x_k)+c_1t\psi_{x_k}(d_k)e$,
which yields a contradiction by letting
$t\to+\infty$.
Therefore, by continuity, there exists a smallest
$\bar t>0$ such that
$\Phi(\bar t)\preceq0$
and
$\Phi_j(\bar t)=0$
for some $j\in\{1,\ldots,m\}$.
It follows that $\Phi(\bar t)\preceq0$,
and hence \eqref{armijo} holds at $\bar t$.
Moreover, there exists $j\in\{1,\ldots,m\}$
such that $\Phi_j(\bar t)=0$.
Since $\Phi_j(t)<0$ for all $t\in(0,\bar t)$,
we have $\Phi_j'(\bar t)\geq0$.
Therefore, combining $0<c_1<c_2<1$, we conclude that
\begin{align*}
\psi_{R_{x_k}(\bar t d_k)}
\big(DR_{x_k}(\bar t d_k)[d_k]\big)
&=\max_{1\leq i\leq m}
D(f_i\circ R_{x_k})(\bar t d_k)[d_k]\\
&\geq D(f_j\circ R_{x_k})(\bar t d_k)[d_k]\\
&\geq c_1\psi_{x_k}(d_k)\\
&>c_2\psi_{x_k}(d_k).
\end{align*}
The proof is completed.
\end{proof}

We now establish the  convergence
of Algorithm~\ref{alg:unified}.
For the theoretical analysis, we set
$\varepsilon=0$. If Algorithm~\ref{alg:unified} terminates finitely,
then $\theta(x_k)=0$ at the last iterate, which
is a Pareto critical point.
Hence, we only consider the case where
Algorithm~\ref{alg:unified} generates an infinite
sequence $\{x_k\}$.

\begin{theorem}
\label{thm:global}
Suppose that Assumption (A1) holds
and the sequence $\{x_k\}$ is generated by Algorithm~\ref{alg:unified}.
Then,
\begin{equation}
\label{eq:scaled_convergence}
\lim_{k\to\infty}
\norm{s_k}_{x_k}
=0
\end{equation}
and
\begin{equation}
\label{eq:global_stationarity}
\lim_{k\to\infty}
\theta(x_k)
=0.
\end{equation}
Moreover, every accumulation point of
$\{x_k\}$ is a Pareto critical point.
\end{theorem}

\begin{proof}
By Proposition~\ref{prop:descent}, we have
\begin{equation}\label{eq:descent_global}
\psi_{x_k}(d_k)
\leq-\eta\|s_k\|_{x_k}^2<0,
\end{equation}
where $\eta=(1-\gamma)\alpha_{\min}>0$.
It follows from \eqref{armijo} and \eqref{eq:descent_global}
that $x_k\in\Omega$ for all $k\geq0$.
Since $\Omega$ is compact and $F$ is continuous,
each sequence $\{f_i(x_k)\}$ is monotonically
decreasing and bounded below.
Hence, we obtain
\begin{equation}\label{eq:F_difference}
\lim_{k\to\infty}
\left(F(x_k)-F(x_{k+1})\right)=0.
\end{equation}

For each $k\geq0$, define
$v_k:=\frac{d_k}{\|d_k\|_{x_k}}$,
$\tau_k:=t_k\|d_k\|_{x_k}$.
Then, we have $\|v_k\|_{x_k}=1$ and
$\tau_kv_k=t_kd_k$.
By the positive homogeneity of $\psi_{x_k}$
and Proposition~\ref{prop:descent}, we obtain
\begin{equation}
\label{eq:d}
-\psi_{x_k}(v_k)
=\frac{-\psi_{x_k}(d_k)}{\|d_k\|_{x_k}}
\geq\frac{\eta\|s_k\|_{x_k}^2}
{\|d_k\|_{x_k}}
\geq\frac{\eta}{1+K}\|s_k\|_{x_k}.
\end{equation}
Suppose, by contradiction, that
\eqref{eq:scaled_convergence} does not hold.
Then there exist a constant $\delta>0$
and a subsequence $\{k_j\}$ such that
$\|s_{k_j}\|_{x_{k_j}}\geq\delta$
for all $j$.
It follows from \eqref{eq:d} that
\begin{equation}\label{eq:normalized_lower}
-\psi_{x_{k_j}}(v_{k_j})
\geq\frac{\eta\delta}{1+K}>0.
\end{equation}
Combining \eqref{armijo},
we obtain
\begin{align*}
F(x_{k_j})-F(x_{k_j+1})
\succeq
-c_1t_{k_j}\psi_{x_{k_j}}(d_{k_j})e
=-c_1\tau_{k_j}\psi_{x_{k_j}}(v_{k_j})e
\succeq \frac{\eta\delta c_1}{1+K} \tau_{k_j}e.
\end{align*}
Hence, by \eqref{eq:F_difference}, we conclude that
\begin{equation*}\label{eq:tau_zero}
\lim_{j\to\infty}\tau_{k_j}=0.
\end{equation*}

On the other hand,
it follows from the weak Wolfe
condition \eqref{wolfe} that
\[
\psi_{R_{x_k}(\tau_kv_k)}
\big(DR_{x_k}(\tau_kv_k)[v_k]\big)
\geq c_2\psi_{x_k}(v_k).
\]
Together with \eqref{eq:normalized_lower},
this implies that
\begin{equation}\label{eq:wolfe_lower}
\begin{split}
\psi_{R_{x_{k_j}}(\tau_{k_j}v_{k_j})}
\big(DR_{x_{k_j}}(\tau_{k_j}v_{k_j})[v_{k_j}]\big)
-\psi_{x_{k_j}}(v_{k_j})
&\geq
(c_2-1)\psi_{x_{k_j}}(v_{k_j})\\
&\geq \frac{\eta\delta (1-c_2)}{1+K} >0.
\end{split}
\end{equation}

Consider the set
 $\mathcal S_{\Omega}=\left\{(x,v)\in T\mathcal M: x\in\Omega,\ \|v\|_x=1\right\}$.
Since $\Omega$ is compact and $\mathcal M$
is finite-dimensional, $\mathcal S_{\Omega}$
is compact.
Define
 $H(x,v,t)= \psi_{R_x(tv)}\big(DR_x(tv)[v]\big)$.
Since each $f_i$ is continuously differentiable
and $R$ is smooth, $H$ is continuous.
Together with $\tau_{k_j}\to0$, this yields
\begin{align*}
\lim_{j\to\infty}
\left[
H(x_{k_j},v_{k_j},\tau_{k_j})
-H(x_{k_j},v_{k_j},0)
\right]=0,
\end{align*}
which contradicts \eqref{eq:wolfe_lower}.
Therefore, \eqref{eq:scaled_convergence} holds.

Furthermore, by \eqref{res}, we have
  $0\leq\theta(x_k) \leq\alpha_{\max}\|s_k\|_{x_k}$.
Thus, \eqref{eq:global_stationarity} holds.
Let $x^*$ be an arbitrary accumulation
point of $\{x_k\}$.
Then there exists a subsequence $\{x_{k_j}\}$
such that $x_{k_j}\to x^*$.
By the continuity of $\theta$ established
in Lemma~\ref{lem:sd}, we deduce
$$
\theta(x^*)=
\lim_{j\to\infty}\theta(x_{k_j})=0.
$$
Therefore, $x^*$ is a Pareto critical point.
\end{proof}

\begin{remark}
The convergence result in
Theorem~\ref{thm:global} establishes
convergence of the entire sequence of
stationarity measures, rather than
merely the existence of a subsequence
whose stationarity measures converge
to zero.
The analysis is independent of the
particular nonnegative conjugate
gradient parameter.
Consequently, it applies simultaneously
to BB-HS, BB-PRP, BB-FR, and BB-DY.
\end{remark}

The preceding analysis also provides
an explicit worst-case bound on the
number of accepted iterations required
to obtain an approximately Pareto
critical point.

\begin{theorem}
\label{thm:complexity}
Suppose that Assumptions (A1), (A2) hold
and the sequence $\{x_k\}$ is generated by Algorithm~\ref{alg:unified}.
Then, for any $\varepsilon>0$, the number of accepted
iterations required to obtain an iterate $x_k$ satisfying
$\theta(x_k)\leq\varepsilon$ is at most
\begin{equation}\label{Nmax}
N_{\max}(\varepsilon)
:=
\left\lceil
\frac{
L\alpha_{\max}^2(1+K)^2
\min_{1\leq i\leq m}
\left\{f_i(x_0)-\underline f_i\right\}
}{
c_1(1-c_2)\eta^2\varepsilon^2
}
\right\rceil,
\end{equation}
where $\eta$
is defined by \eqref{eta}, $\underline f_i = \min_{x\in\Omega}f_i(x)$ and $\lceil w\rceil$
denotes the smallest integer no less than $w$.
Consequently, the worst-case accepted-iteration
complexity of the proposed algorithm is
$\mathcal{O}(\varepsilon^{-2})$.
\end{theorem}

\begin{proof}
From the proof of Theorem~\ref{thm:global}, one concludes that $x_k\in\Omega$ for all $k\geq0$.
By the Wolfe condition \eqref{wolfe} and Assumption (A2), we obtain
\[
\begin{aligned}
(c_2-1)\psi_{x_k}(d_k)
&\leq
|\psi_{R_{x_k}(t_kd_k)}(\mathcal T_kd_k)-\psi_{x_k}(d_k)| \\
&\leq
|\max_i D(f_i\circ R_{x_k})(t_kd_k)[d_k]-\max_i D(f_i\circ R_{x_k})(0)[d_k]| \\
&\leq
\max_i \left|D(f_i\circ R_{x_k})(t_kd_k)[d_k]-D(f_i\circ R_{x_k})(0)[d_k]\right|\\
&\leq
Lt_k\norm{d_k}_{x_k}^2,
\end{aligned}
\]
where $L=\max_i L_i$.
It follows that
\begin{equation}
\label{eq:stepsize_lower}
t_k
\geq
\frac{(1-c_2)(-\psi_{x_k}(d_k))}
{L\norm{d_k}_{x_k}^2}.
\end{equation}
Using \eqref{armijo} and
\eqref{eq:stepsize_lower},
for every $i\in\{1,\ldots,m\}$, we have
\[
\begin{aligned}
f_i(x_k)-f_i(x_{k+1})
&\geq
\frac{c_1(1-c_2)}{L}
\frac{\psi_{x_k}(d_k)^2}{\|d_k\|_{x_k}^2}\\
&\geq
\frac{c_1(1-c_2)\eta^2}{L(1+K)^2}
\|s_k\|_{x_k}^2\\
&\geq
\frac{c_1(1-c_2)\eta^2}
{L\alpha_{\max}^2(1+K)^2}
\theta(x_k)^2.
\end{aligned}
\]

If $\theta(x_0)\leq\varepsilon$, the conclusion
holds trivially. Otherwise,
suppose by contradiction that
\[
\theta(x_k)>\varepsilon,\quad
k=0,\ldots,N_{\max}(\varepsilon).
\]
Then, for each $k=0,\ldots,N_{\max}(\varepsilon)-1$,
we obtain
\[
f_i(x_k)-f_i(x_{k+1})
>
\frac{c_1(1-c_2)\eta^2}
{L\alpha_{\max}^2(1+K)^2}
\varepsilon^2.
\]

Summing the above inequality over
$k=0,\ldots,N_{\max}(\varepsilon)-1$ and using
the lower boundedness of $f_i$, we obtain
\[
\begin{aligned}
f_i(x_0)-\underline f_i
\geq
f_i(x_0)-f_i(x_{N_{\max}(\varepsilon)})
>
\frac{c_1(1-c_2)\eta^2}
{L\alpha_{\max}^2(1+K)^2}
N_{\max}(\varepsilon)\varepsilon^2.
\end{aligned}
\]
Since this inequality holds for every
$i\in\{1,\ldots,m\}$, by \eqref{Nmax}, we have
\begin{align*}
 \min_{1\leq i\leq m} \left\{f_i(x_0)-\underline f_i\right\}
>
\frac{c_1(1-c_2)\eta^2}
{L\alpha_{\max}^2(1+K)^2}
N_{\max}(\varepsilon)\varepsilon^2
\geq
\min_{1\leq i\leq m} \left\{f_i(x_0)-\underline f_i\right\},
\end{align*}
which is a contradiction.
Therefore, there exists an index
$k\leq N_{\max}(\varepsilon)$ such that
$\theta(x_k)\leq\varepsilon$.
The desired complexity bound follows immediately
from the definition of $N_{\max}(\varepsilon)$.
\end{proof}

\begin{remark}
\label{rem:complexity}
{\rm (i)} Substituting
$\eta=(1-\gamma)\alpha_{\min}$
into \eqref{Nmax} gives
\[
N_{\max}(\varepsilon)
=
\left\lceil
\frac{
L\min_{1\leq i\leq m}\{f_i(x_0)-\underline f_i\}
}{
c_1(1-c_2)
}
\left(
\frac{\alpha_{\max}}{\alpha_{\min}}
\right)^2
\left(
\frac{1+K}{1-\gamma}
\right)^2
\frac{1}{\varepsilon^2}
\right\rceil.
\]
Thus, with the remaining quantities fixed,
the complexity constant inside the ceiling
function increases with the ratio
$\alpha_{\max}/\alpha_{\min}$,
with $K$, and with $\gamma$.
This observation motivates the investigation
of the sensitivity of the proposed framework
to these parameters.

{\rm (ii)}
When $\M=\mathbb{R}^n$, the proposed methods
reduce to multiobjective BB conjugate gradient
methods in Euclidean space.
Compared with the conjugate gradient methods
in \cite{LucambioPrudente2018}, which require
different convergence conditions for different
conjugate gradient parameters and mainly establish
$\liminf_{k\to\infty}\theta(x_k)=0$,
the proposed methods achieve
$\lim_{k\to\infty}\theta(x_k)=0$.
Compared with the BB descent method in
\cite{ChenTangYang2023}, the proposed methods further
incorporate conjugate gradient information
and provide an explicit worst-case iteration
complexity bound of $\mathcal{O}(\varepsilon^{-2})$.

\end{remark}

\section{Sensitivity Analysis}
\label{sec:sensitivity}

The proposed framework involves two
distinct groups of parameters:
the componentwise spectral scaling
parameters and the regularization
parameters controlling the historical
correction.
In this section, we examine how the
algorithmic parameters affect the BB scaling
parameters, the regularized conjugate gradient
coefficient, and the theoretical complexity
constant.
The analysis is conducted for fixed iteration
data and does not constitute a perturbation
analysis of the entire sequence generated
by the algorithm.

We now present the influence of
the mixing parameter $\ell$ in the
componentwise BB scaling strategy.
For $c_{i,k}>0$,
$\alpha^{B1}$ and $\alpha^{B2}$ are defined by \eqref{eq:BB12}.
The combined scaling
parameter is
$$
\alpha(\ell)=
\mathcal{S}
\bigl(
(1-\ell)\alpha^{B1}
+
\ell\alpha^{B2}
\bigr),
$$
where $\mathcal{S}(\cdot)=\max\left\{\alpha_{\min},\min\left\{\cdot,\alpha_{\max}\right\}\right\}$.
\begin{proposition}
\label{prop:mixing_sensitivity}
For fixed secant quantities $z_{k+1}$ and
$y_{i,k}$ with $c_{i,k}>0$, let
$\alpha^{B1}$ and $\alpha^{B2}$ be defined
by \eqref{eq:BB12}.
The function
$\ell\mapsto\alpha(\ell)$ is
nondecreasing on $[0,1]$.
Moreover, for any
$\ell,\widetilde\ell\in[0,1]$,
\begin{equation*}
\label{eq:mixing_sensitivity}
\left|
\alpha(\ell)
-
\alpha(\widetilde\ell)
\right|
\leq
\left|
\ell-\widetilde\ell
\right|
\bigl(
\alpha^{B2}-\alpha^{B1}
\bigr).
\end{equation*}
\end{proposition}

\begin{proof}
By \eqref{eq:bb_order}, we have
$0<\alpha^{B1}\leq\alpha^{B2}$.
Then, the affine function
$
\overline\alpha(\ell)
=
\alpha^{B1}
+
\ell(\alpha^{B2}-\alpha^{B1})
$
is nondecreasing in $\ell$.
The  mapping
\[
\mathcal{S}(a)
=
\max\{
\alpha_{\min},
\min\{a,\alpha_{\max}\}
\}
\]
is nondecreasing and Lipschitz
continuous with constant one.
Therefore, $\alpha(\ell)$ is
nondecreasing.
Furthermore, we have
\begin{align*}
\left|
\alpha(\ell)
-
\alpha(\widetilde\ell)
\right|
\leq
\left|
\overline\alpha(\ell)
-
\overline\alpha(\widetilde\ell)
\right|
=
\left|
\ell-\widetilde\ell
\right|
\bigl(
\alpha^{B2}-\alpha^{B1}
\bigr).
\end{align*}
This completes the proof.
\end{proof}

We next consider the influence of the regularization parameters and the safeguarding interval.
For fixed iteration data with $s_k\neq0$, $\T_{k-1}d_{k-1}\neq0$, and a fixed nonnegative parameter, differentiation of \eqref{eq:unified_beta} gives
\[
\frac{\partial\beta_k}{\partial\gamma}=
\frac{\beta_k^2[\psi_{x_k,\alpha_k}(\T_{k-1}d_{k-1})]_+}{\gamma^2\norm{s_k}_{x_k}^2}\geq0,
\quad
\frac{\partial\beta_k}{\partial K}=
\frac{\beta_k^2\norm{\T_{k-1}d_{k-1}}_{x_k}}{K^2\norm{s_k}_{x_k}}\geq0.
\]
The same identities hold for $r_k=+\infty$ by differentiating $1/u_k$.
Smaller values of $\gamma$ or $K$ lead to
stronger regularization and a smaller
contribution of the historical direction
for fixed iteration data.

Remark~\ref{rem:complexity} shows that, with other quantities fixed, the complexity constant grows quadratically with $\alpha_{\max}/\alpha_{\min}$. A wider interval allows more flexible BB scaling, while a narrower interval limits extreme scaling. These observations motivate the experiments with $\ell$, $\gamma$, $K$ and the safeguarding interval. All sensitivity statements concern fixed iteration data and do not imply monotonicity of computational performance.

\section{Numerical Experiments}
\label{sec:numerical}

In this section, we conduct numerical experiments to
evaluate the performance of the proposed methods.
We first discuss the influence of the algorithmic
parameters, then examine the numerical contributions
of componentwise BB scaling and regularized conjugate
directions, and finally compare the proposed methods
with existing methods on common and ill-conditioned
test problems.

We consider the unit sphere
 $
\mathbb{S}^{n-1}
=\{x\in\mathbb{R}^{n}: x^{\top}x=1\}
 $
and the Stiefel manifold
$\mathrm{St}(n,p)
=\{X\in\mathbb{R}^{n\times p}:X^{\top}X=I_p\}$, where $I_p \in \mathbb{R}^{ p\times p}$ is the identity matrix.
For the unit sphere, the tangent space,
orthogonal projection onto the tangent space,
and retraction are given by \cite{Absil2008}
\begin{align*}
T_x\mathbb{S}^{n-1}
=\{v\in\mathbb{R}^{n}:x^{\top}v=0\},\,\,
P_x(v)
=(I_n-xx^{\top})v,
\end{align*}
and $R_x(v)=\frac{x+v}{\|x+v\|}$,
respectively.
For the Stiefel manifold, the corresponding
expressions are given by \cite{Absil2008}
\begin{align*}
 T_X\mathrm{St}(n,p)=\{V\in\mathbb{R}^{n\times p}: X^{\top}V+V^{\top}X=0\},\,\,
P_X(V) =V-X\operatorname{sym}(X^{\top}V),
\end{align*}
and   $R_X(V)=\operatorname{qf}(X+V)$, where
$\operatorname{sym}(A)=(A+A^{\top})/2$
and $\operatorname{qf}(A)$ denotes the $Q$ factor
of the thin QR decomposition of $A$ with positive
diagonal entries in the upper triangular factor.

All algorithms are implemented in MATLAB.
The BB descent direction is computed using
the MATLAB solver \texttt{quadprog} through
an equivalent quadratic programming formulation
of the corresponding subproblem.
We consider six classes of test problems,
as summarized in Table~\ref{tab:test_families}.
For the common test  problems, we consider
$n\in\{10,20\}$ and set $p=5$ for the matrix problems.
By considering different dimensions and variants of
the six problem families, we obtain a total of
23 problem instances.
To reduce the influence of the initial point on
numerical performance, each problem instance is tested
with ten randomly generated feasible initial points.
The initial points are generated by normalizing Gaussian
random vectors on the sphere and by applying thin QR
decompositions to Gaussian random matrices on the
Stiefel manifold.
All methods use the same problems and initial points
within each experimental setting to ensure a fair
comparison.

\begin{table}[htbp]
\centering
\caption{Description of the  common test problem families.}
\label{tab:test_families}
\small
\renewcommand{\arraystretch}{1.2}
\begin{tabular}{clp{0.57\textwidth}c}
\toprule
Family & Manifold & Objective functions and variants
& Instances\\
\midrule

1 & $\mathbb{S}^{1}$
& $f_1(x)=x^{\top}Ax$ and $f_2(x)=x_1+x_2$,
where $A$ is the identity matrix, the all-ones matrix,
or $\left(\begin{smallmatrix}1&2\\2&2\end{smallmatrix}\right)$.
& 3\\

2 & $\mathbb{S}^{n-1}$
& $f_i(x)=x^{\top}A_ix$, where
$A_2=A_1+ee^{\top}$.
& 2\\

3 & $\mathrm{St}(n,p)$
& $f_i(X)=\|A_iX-XB_i\|_F^2$,
with independent symmetric matrices or simultaneous
identity shifts.
& 4\\

4 & $\mathrm{St}(n,p)$
& $f_i(X)=\|N_i-XX^{\top}N_i\|_F^2$,
with independent symmetric matrices or an identity shift.
& 4\\

5 & $\mathbb{S}^{n-1}$
& $f_i(x)=x^{\top}A_ix$, where $A_i$ are symmetric
positive definite matrices with prescribed spectral
distributions.
& 6\\

6 & $\mathrm{St}(n,p)$
& $f_i(X)=\|A_iX-XB_i\|_F$,
with independent Gaussian matrices and different
objective scaling factors.
& 4\\

\midrule
\multicolumn{3}{r}{Total} & 23\\
\bottomrule
\end{tabular}
\end{table}

In addition to the common test  problems, we consider
a class of ill-conditioned multiobjective
quadratic optimization problems of the form
\begin{equation*}\label{ill}
\min_{x\in\mathbb{S}^{n-1}}
F(x)=
\left(x^{\top}A_1x,\ x^{\top}A_2x\right)^{\top},
\end{equation*}
where $A_1$ and $A_2$ are symmetric positive definite
matrices constructed as
\[
A_i=U_i\Lambda_iU_i^{\top},\quad i=1,2,
\]
with independently generated orthogonal matrices $U_i$.
The eigenvalues of $A_1$ are logarithmically distributed
over $[1,\kappa]$, whereas those of $A_2$ are
logarithmically distributed over $[1,10^2]$.
We consider
\[
n\in\{10,20,50\},\quad
\kappa\in\{10^2,10^4,10^6\}.
\]
For each combination of $n$ and $\kappa$, ten common
feasible initial points are generated, resulting in
nine problem instances.

The four proposed methods are denoted by BB-HS,
BB-PRP, BB-FR and BB-DY.
We consider four comparison methods: CFS-FR \cite{ChenFukudaSato2025}, CFS-DY \cite{ChenFukudaSato2025}, NH-FR \cite{NajafiHajarian2023} and NH-DY \cite{NajafiHajarian2023}.
For these unscaled comparison methods, we set
$s_k=s(x_k;e)$.
The corresponding conjugate gradient parameters are
summarized in Table~\ref{tab:comparison_parameters}.
To ensure a common computational setting, these methods
use the same retractions, vector transport, line search
and stopping criterion as the proposed methods.

\begin{table}[htbp]
\centering
\caption{Conjugate gradient parameters of the comparison methods.}
\label{tab:comparison_parameters}
\renewcommand{\arraystretch}{2.2}
\begin{tabular}{lc}
\toprule
Method & Conjugate gradient parameter $\beta_k$\\
\midrule

CFS-FR &
$\displaystyle
\frac{\psi_{x_k}(s_k)}
{\psi_{x_{k-1}}(s_{k-1})}$\\

CFS-DY &
$\displaystyle
\frac{-\psi_{x_k}(s_k)}
{\psi_{x_k}(\mathcal{T}_{k-1}d_{k-1})
-\psi_{x_{k-1}}(d_{k-1})}$\\

NH-FR &
$\displaystyle
\frac{0.8\psi_{x_k}(s_k)}
{\psi_{x_{k-1}}(s_{k-1})}$\\

NH-DY &
$\displaystyle
\frac{-0.9\psi_{x_k}(s_k)}
{\psi_{x_k}(\mathcal{T}_{k-1}d_{k-1})
-\psi_{x_{k-1}}(d_{k-1})}$\\
\bottomrule
\end{tabular}
\end{table}

To discuss the contributions of the individual
algorithmic components, we also consider the Riemannian
multiobjective steepest descent method (SD), the BB
descent method (BB-SD) obtained by setting $\beta_k=0$
in the proposed framework, and four unit-scale regularized
conjugate gradient methods, denoted by R-HS, R-PRP,
R-FR and R-DY, obtained by setting $\alpha_{i,k}=1$
for all $i$ and $k$.
Thus, a total of 14 methods are included in the main
numerical comparisons.
The Wolfe parameters are
set to $c_1=10^{-4}$ and $c_2=0.1$, and the initial
trial step size is set to one.
The stopping tolerance is $\varepsilon=10^{-4}$,
and the maximum number of  iterations is 2000.
The influence of the BB mixing parameter $\ell$,
the regularization parameters $\gamma$ and $K$, and
the safeguarding interval
$[\alpha_{\min},\alpha_{\max}]$
is investigated in
Section~\ref{subsec:numerical_sensitivity}.

All methods employ the same unscaled stationarity measure
\[
\theta(x_k)=\|s(x_k;e)\|_{x_k}.
\]
A run is regarded as successful if the termination
criterion $\theta(x_k)\leq\varepsilon$ is satisfied.
The run is classified as unsuccessful if it exceeds the computational budget or encounters numerical difficulties.

We report the success rate (SR), the number of
iterations (Iter), the number of joint objective function
and gradient evaluations (EvalFJ), and the computational
time in seconds (Time). The computational costs are reported as medians over
successful runs.
We additionally consider the hypervolume (HV), purity and spread.
Purity measures the proportion of the nondominated
objective vectors obtained by a method that belong
to the pooled nondominated set, while spread measures
the extent of its approximation in the objective space.
The empirical reference set is used only for relative
numerical comparisons and is not assumed to coincide
with the true Pareto front.
To compare the performance of the methods,
we employ performance profiles \cite{DM}.
Let $t_{p,a}$ denote the performance measure of
algorithm $a$ on test case $p$.
For a measure to be minimized, the performance ratio
is defined by
\[
r_{p,a}
=\frac{t_{p,a}}
{\min_{b\in\mathcal{A}}t_{p,b}},
\]
where $\mathcal{A}$ denotes the set of compared algorithms.
The performance profile of algorithm $a$ is given by
\[
\rho_a(\tau)
=\frac{1}{|\mathcal{P}|}
\left|\{p\in\mathcal{P}:r_{p,a}\leq\tau\}\right|,
\quad \tau\geq1,
\]
where $\mathcal{P}$ denotes the set of test cases.

Since different algorithms may succeed on different
subsets of the test collection, we also report paired
median ratios.
For two algorithms $a$ and $b$, let $\mathcal{P}_{a,b}$
denote the set of commonly successful runs with positive
iteration counts.
The paired median ratio for a computational cost
measure $t$ is defined by
\begin{equation*}
R_{a,b}^{(t)}
=\operatorname{median}_{p\in\mathcal{P}_{a,b}}
\left\{\frac{t_{p,a}}{t_{p,b}}\right\}.
\end{equation*}
A ratio smaller than one favors algorithm $a$.
The number of paired runs is denoted by
$N=|\mathcal{P}_{a,b}|$.

\subsection{Parameter Selection}
\label{subsec:numerical_sensitivity}

Motivated by the theoretical sensitivity analysis
in Section~\ref{sec:sensitivity}, we first investigate the influence of
the BB mixing parameter $\ell$, the regularization
parameters $\gamma$ and $K$, and the safeguarding
interval on the numerical performance of the proposed
methods.

The experiments are conducted on the common test  problems by varying one parameter setting at a time
while keeping the remaining parameters fixed.
The default parameter values are set to
$\ell=0.5$, $\gamma=0.8$, $K=5$, and
$[\alpha_{\min},\alpha_{\max}]=[10^{-8},10^8]$.
For the BB mixing parameter, we consider
$\ell\in\{0,0.5,1\}$.
For the regularization parameters, we consider
\[
(\gamma,K)\in
\{(0.8,5),(0.5,5),(0.8,2)\}.
\]
We also compare the baseline safeguarding interval
with the narrower interval $[10^{-3},10^2]$.

Table~\ref{tab:parameter_sensitivity} reports the
numbers of successful runs for the four proposed
methods and the total number of direction-related
failures across these methods. Total denotes the number of successful runs,
and DF denotes the total number of direction-related
failures. For the BB mixing parameter, the total numbers of
successful runs corresponding to $\ell=0$, $0.5$
and $1$ are 774, 771 and 762, respectively.
The success rates are therefore relatively
insensitive to $\ell$ within the considered settings.
Moreover, the corresponding numbers of direction-related
failures are 100, 58 and 70, respectively.
These results suggest that the intermediate choice
$\ell=0.5$ provides a reasonable compromise between
evaluation efficiency and numerical robustness.
Regarding the regularization parameters, reducing
$\gamma$ from $0.8$ to $0.5$ decreases the number
of direction-related failures from 58 to 45,
whereas reducing $K$ from 5 to 2 decreases this
number to 29.
These observations are consistent with the theoretical
sensitivity analysis, according to which smaller
values of $\gamma$ or $K$ impose stronger restrictions
on the contribution of the historical direction.
As for the safeguarding interval, the narrower
interval yields 762 successful runs, compared with
771 for the baseline interval.
These results indicate that restricting the range
of spectral scaling can substantially affect the
contribution of the historical direction.

\begin{table}[htbp]
\centering
\caption{Sensitivity of the proposed methods to
the algorithmic parameters. }
\label{tab:parameter_sensitivity}
\small
\renewcommand{\arraystretch}{1.2}
\begin{tabular}{lrrrrrr}
\toprule
Setting & BB-HS & BB-PRP & BB-FR & BB-DY
& Total & DF\\
\midrule
Default      & 192 & 193 & 193 & 193 & 771 & 58\\
$\ell=0$      & 193 & 196 & 195 & 190 & 774 & 100\\
$\ell=1$      & 193 & 193 & 187 & 189 & 762 & 70\\
$\gamma=0.5$  & 194 & 195 & 192 & 191 & 772 & 45\\
$K=2$         & 192 & 199 & 193 & 192 & 776 & 29\\
Narrow interval
              & 186 & 187 & 193 & 196 & 762 & 61\\
\bottomrule
\end{tabular}

\medskip
\parbox{0.95\textwidth}{\footnotesize
}
\end{table}

Overall, the relatively small variations in the
success rates indicate that the proposed methods
are robust with respect to the algorithmic
parameters. The numerical results reveal a trade-off
between computational efficiency and numerical
robustness under different parameter settings.
The default setting provides a reasonable balance
between these two aspects.
Therefore, unless otherwise specified, we retain
$\ell=0.5$, $\gamma=0.8$,  $K=5$,
and
$
[\alpha_{\min},\alpha_{\max}]
=[10^{-8},10^8]
$
as the default parameter settings for the subsequent
numerical experiments.

\subsection{Effects of BB Scaling and Regularized
Conjugate Directions}
\label{subsec:ablation}

We now
discuss the numerical contributions of the two
main parts of the proposed framework:
componentwise BB scaling and regularized conjugate
directions.

To examine the effect of BB scaling, we compare
each proposed method with its unit-scale counterpart.
To assess the benefit of incorporating regularized
conjugate directions, we compare the proposed methods
with BB-SD.
Table~\ref{tab:ablation} reports the paired median
computational cost ratios on the common and
ill-conditioned test  problems.

\begin{table}[htbp]
\centering
\caption{Paired median computational cost ratios on
the general and ill-conditioned test problems. Ratios below one favor the first method, and
ratios closer to zero indicate greater
computational advantages.}
\label{tab:ablation}
\small
\renewcommand{\arraystretch}{1.12}
\begin{tabular}{llrrrr}
\toprule
Method & Comparator & $N$ & Iter & EvalFJ & Time\\
\midrule
\multicolumn{6}{c}{General problems}\\
\midrule
BB-HS  & R-HS  & 161 & 0.974 & 0.383 & 1.655\\
BB-PRP & R-PRP & 161 & 0.954 & 0.403 & 1.592\\
BB-FR  & R-FR  & 158 & 0.918 & 0.381 & 1.562\\
BB-DY  & R-DY  & 158 & 1.000 & 0.445 & 1.732\\
\midrule
BB-HS  & BB-SD & 165 & 0.415 & 0.424 & 0.415\\
BB-PRP & BB-SD & 163 & 0.443 & 0.418 & 0.437\\
BB-FR  & BB-SD & 164 & 0.453 & 0.423 & 0.456\\
BB-DY  & BB-SD & 165 & 0.483 & 0.456 & 0.484\\
\midrule
\multicolumn{6}{c}{Ill-conditioned problems}\\
\midrule
BB-HS  & R-HS  & 41 & 0.967 & 0.317 & 1.745\\
BB-PRP & R-PRP & 40 & 0.989 & 0.326 & 1.857\\
BB-FR  & R-FR  & 33 & 0.887 & 0.308 & 1.655\\
BB-DY  & R-DY  & 33 & 0.912 & 0.303 & 1.696\\
\midrule
BB-HS  & BB-SD & 39 & 0.181 & 0.185 & 0.176\\
BB-PRP & BB-SD & 40 & 0.224 & 0.216 & 0.241\\
BB-FR  & BB-SD & 37 & 0.253 & 0.239 & 0.253\\
BB-DY  & BB-SD & 39 & 0.235 & 0.254 & 0.240\\
\bottomrule
\end{tabular}
\end{table}


Compared with their unit-scale counterparts, the
proposed methods reduce the number of joint objective
function and gradient evaluations by approximately
$55.5\%$--$61.9\%$ on the common test problems and
$67.4\%$--$69.7\%$ on the ill-conditioned problems,
as measured by the paired median ratios.
The corresponding iteration ratios remain relatively
close to one, indicating that the principal numerical
advantage of componentwise BB scaling lies in its
evaluation efficiency.
However, the computational time ratios range from
$1.562$ to $1.732$ on the common test problems and from
$1.655$ to $1.857$ on the ill-conditioned problems.
This increase in computational time may be attributed
to the additional computational effort associated
with componentwise BB scaling.
Specifically, BB scaling requires solving an additional
direction-finding subproblem and performing extra vector
transports and inner product computations at each iteration.
These additional costs may outweigh the savings in
function and gradient evaluations.

Compared with BB-SD, the proposed methods achieve
substantial reductions in all three computational
cost measures.
On the common test  problems, the reductions in
iteration counts range from approximately $51.7\%$
to $58.5\%$, while those in evaluation counts range
from $54.4\%$ to $58.2\%$.
The corresponding computational time reductions
range from $51.6\%$ to $58.5\%$.
The improvements over BB-SD are more pronounced
on the ill-conditioned test problems, where the
reductions in iteration counts range from
$74.7\%$ to $81.9\%$, and the computational time
reductions range from $74.7\%$ to $82.4\%$.
These observations suggest that incorporating
regularized historical search information is
particularly beneficial for ill-conditioned problems.

In summary, the two algorithmic ingredients provide
complementary numerical benefits: componentwise BB
scaling improves evaluation efficiency, while the
incorporation of regularized conjugate directions
reduces the computational cost relative
to BB-SD.
The latter comparison assesses the combined effect
of introducing a historical direction and its
regularized coefficient, rather than isolating
the effect of regularization alone.

\subsection{Numerical Comparisons}
\label{subsec:numerical_comparisons}

We now compare the numerical performance
of the proposed methods with the comparison methods
on the common and ill-conditioned test problems,
using the default parameter settings specified in
Section~\ref{subsec:numerical_sensitivity}.
Table~\ref{tab:general_summary} summarizes the
numerical results on the common test problems.

\begin{table}[htbp]
\centering
\caption{Numerical results on the common test  problems.}
\label{tab:general_summary}
\small
\renewcommand{\arraystretch}{1.12}
\begin{tabular}{lrrrrr}
\toprule
Method & Success & SR (\%) & Iter & EvalFJ & Time (s)\\
\midrule
BB-HS  & 192/230 & 83.48 & 62   & 124   & 0.3232\\
BB-PRP & 193/230 & 83.91 & 62   & 126   & 0.3449\\
BB-FR  & 193/230 & 83.91 & 66   & 139   & 0.3751\\
BB-DY  & 193/230 & 83.91 & 69   & 148   & 0.3902\\
\midrule
CFS-FR & 72/230  & 31.30 & 34.5 & 167   & 0.0970\\
CFS-DY & 88/230  & 38.26 & 37   & 135.5 & 0.0976\\
NH-FR  & 143/230 & 62.17 & 54   & 252   & 0.1649\\
NH-DY  & 172/230 & 74.78 & 65   & 360.5 & 0.2234\\
\midrule
SD     & 169/230 & 73.48 & 102  & 565   & 0.3745\\
BB-SD  & 187/230 & 81.30 & 151  & 276   & 0.8509\\
R-HS   & 184/230 & 80.00 & 63.5 & 267   & 0.1949\\
R-PRP  & 186/230 & 80.87 & 60   & 258   & 0.1947\\
R-FR   & 180/230 & 78.26 & 77   & 349   & 0.2507\\
R-DY   & 181/230 & 78.70 & 70   & 322   & 0.2257\\
\bottomrule
\end{tabular}
\end{table}

As shown in Table~\ref{tab:general_summary}, the four
proposed methods achieve success rates between
$83.48\%$ and $83.91\%$, outperforming all the
considered comparison methods in terms of this measure.
In particular, their success rates are higher than
those of the comparison methods,
which range from $31.30\%$ to $74.78\%$.
Among the proposed variants, BB-HS and BB-PRP exhibit
relatively favorable computational performance.
BB-HS requires a median of 124 joint objective function
and gradient evaluations, whereas BB-PRP, BB-FR and
BB-DY require 126, 139 and 148, respectively.
Compared with SD, the proposed methods achieve higher
success rates and require substantially fewer evaluations.
They also require fewer iterations and less computational
time than BB-SD.
These observations are consistent with the paired
comparisons reported in Table~\ref{tab:ablation}.

\begin{figure}[htbp]
\centering
\includegraphics[width=0.48\textwidth]
{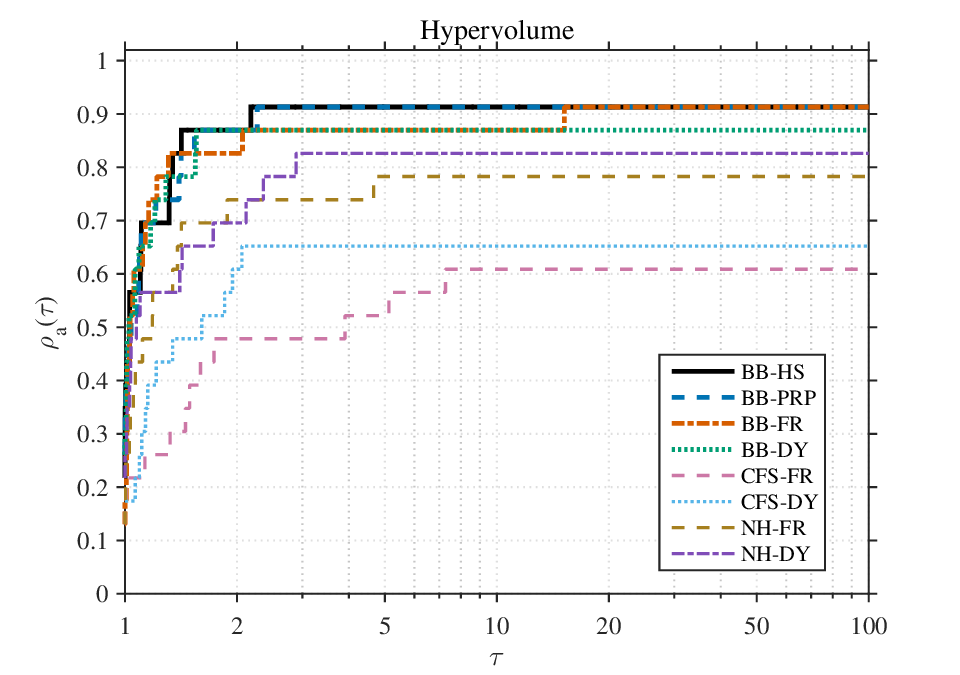}
\hfill
\includegraphics[width=0.48\textwidth]
{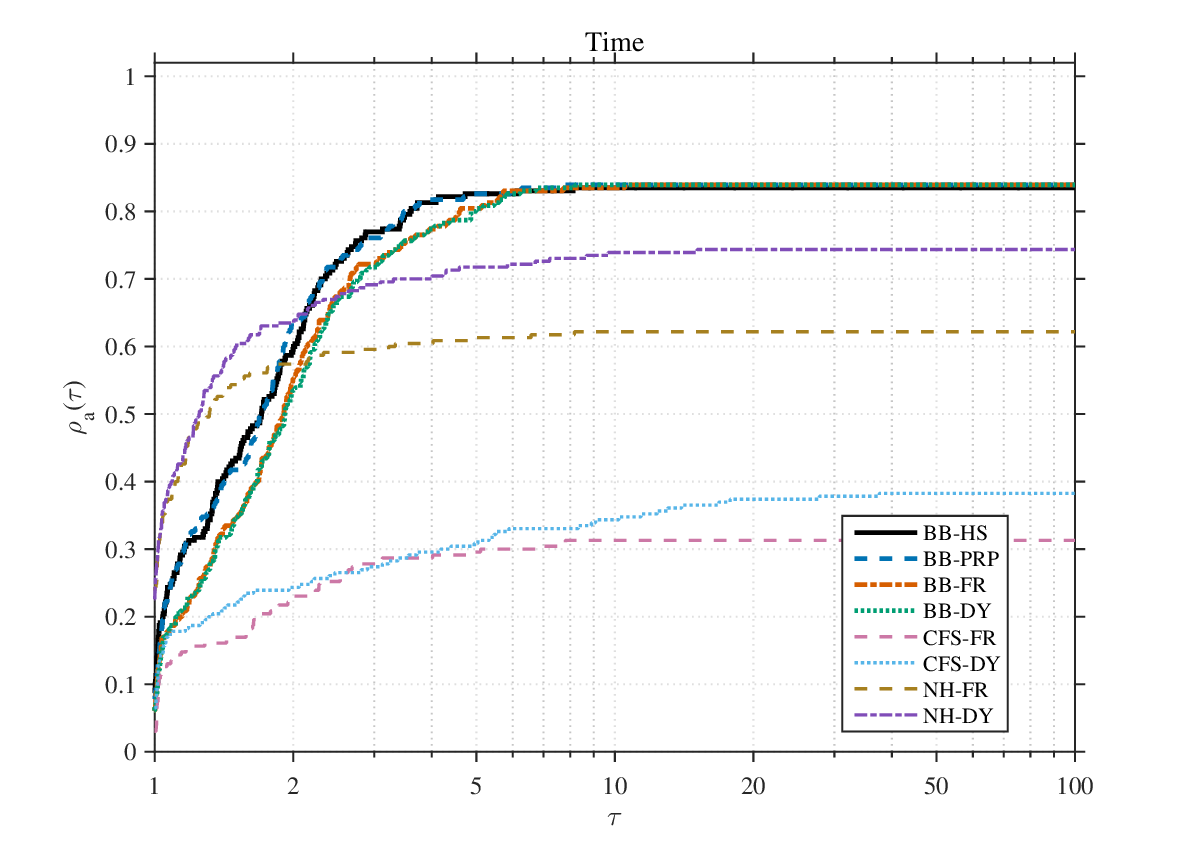}

\medskip

\includegraphics[width=0.48\textwidth]
{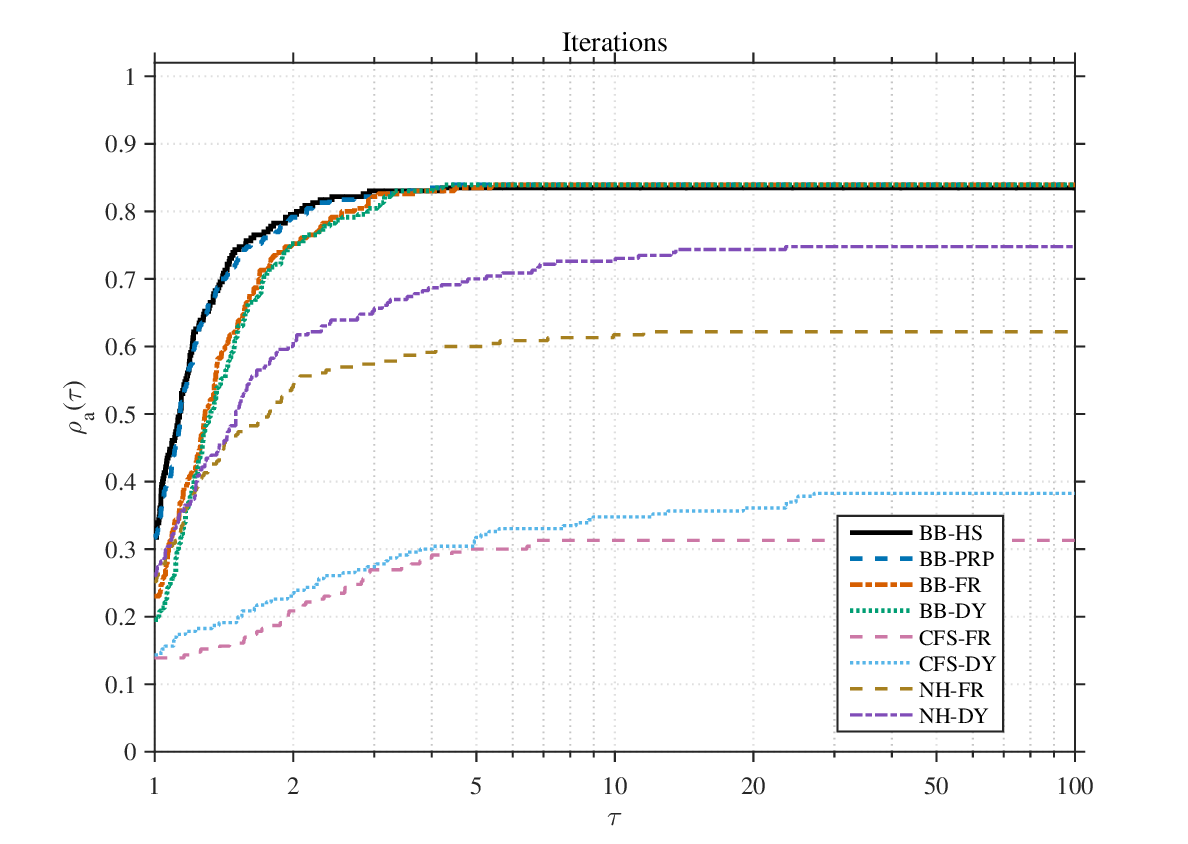}
\hfill
\includegraphics[width=0.48\textwidth]
{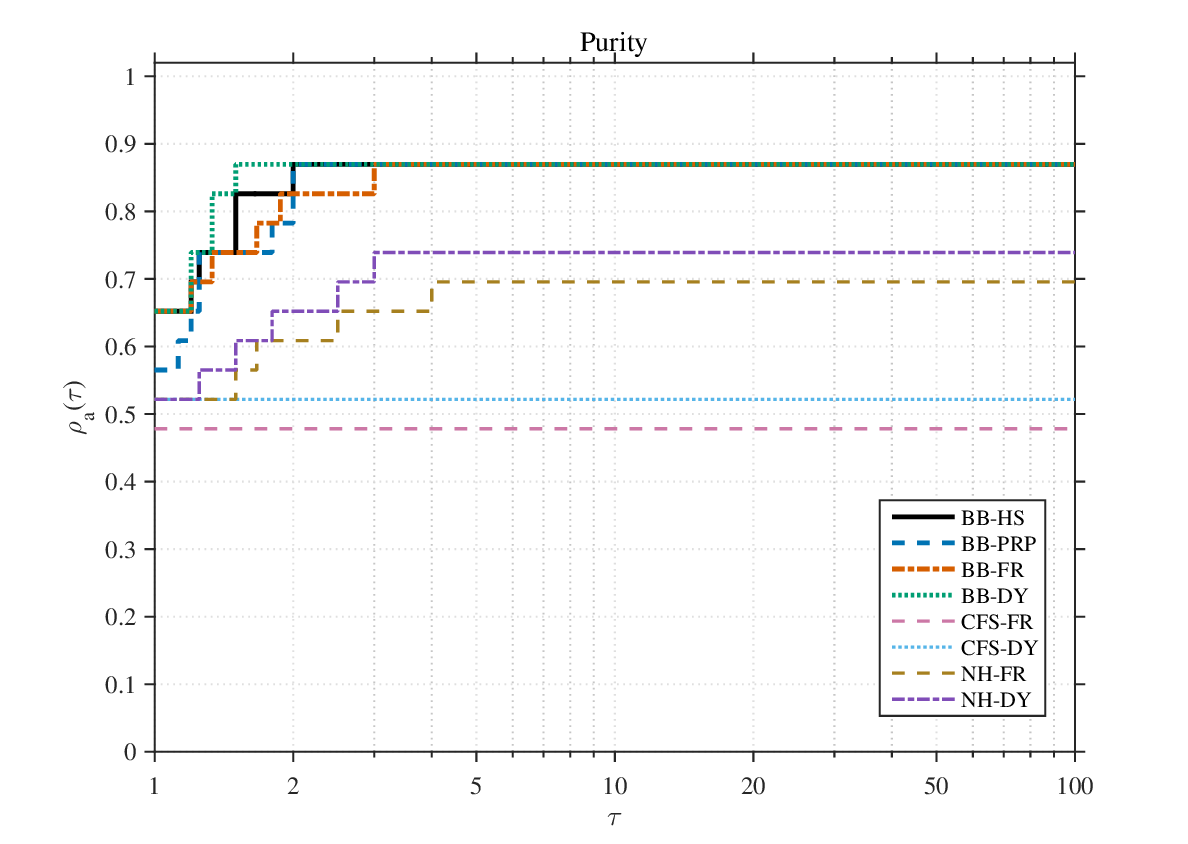}

\medskip

\includegraphics[width=0.48\textwidth]
{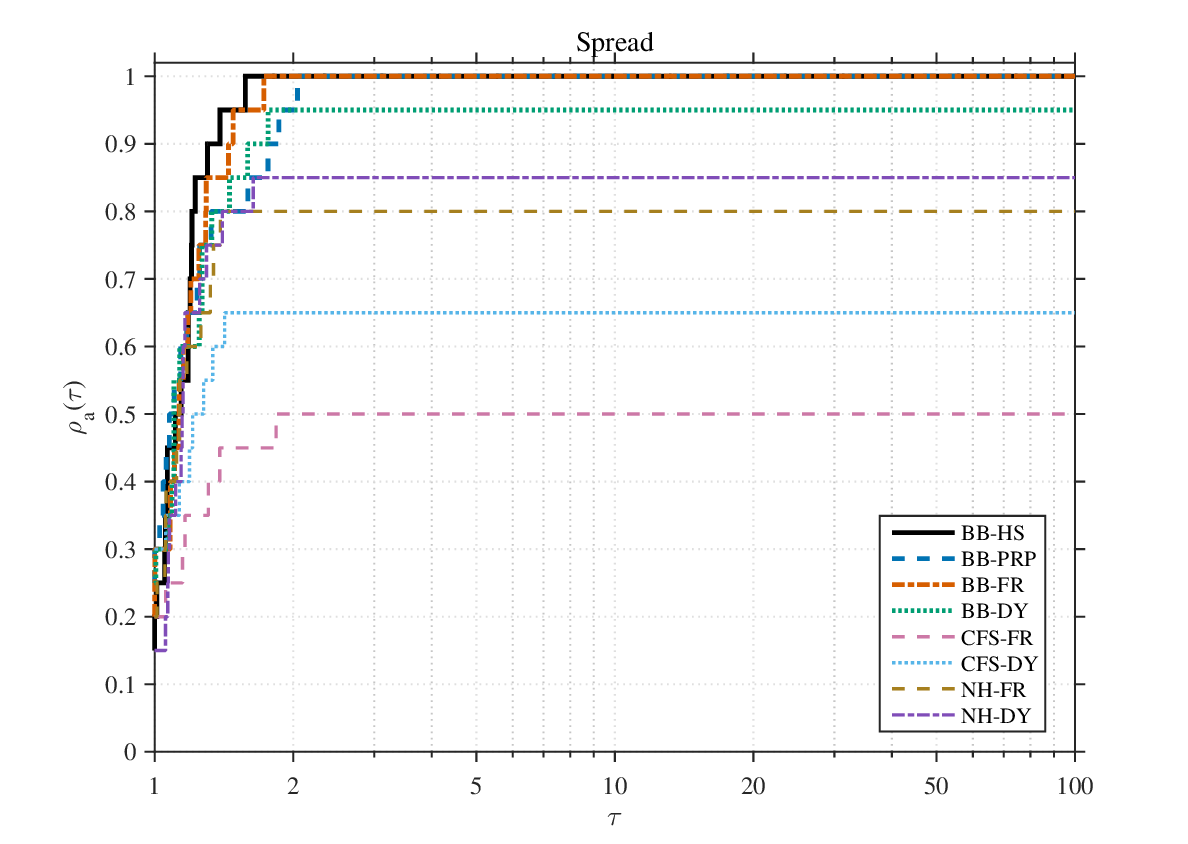}
\hfill
\includegraphics[width=0.48\textwidth]
{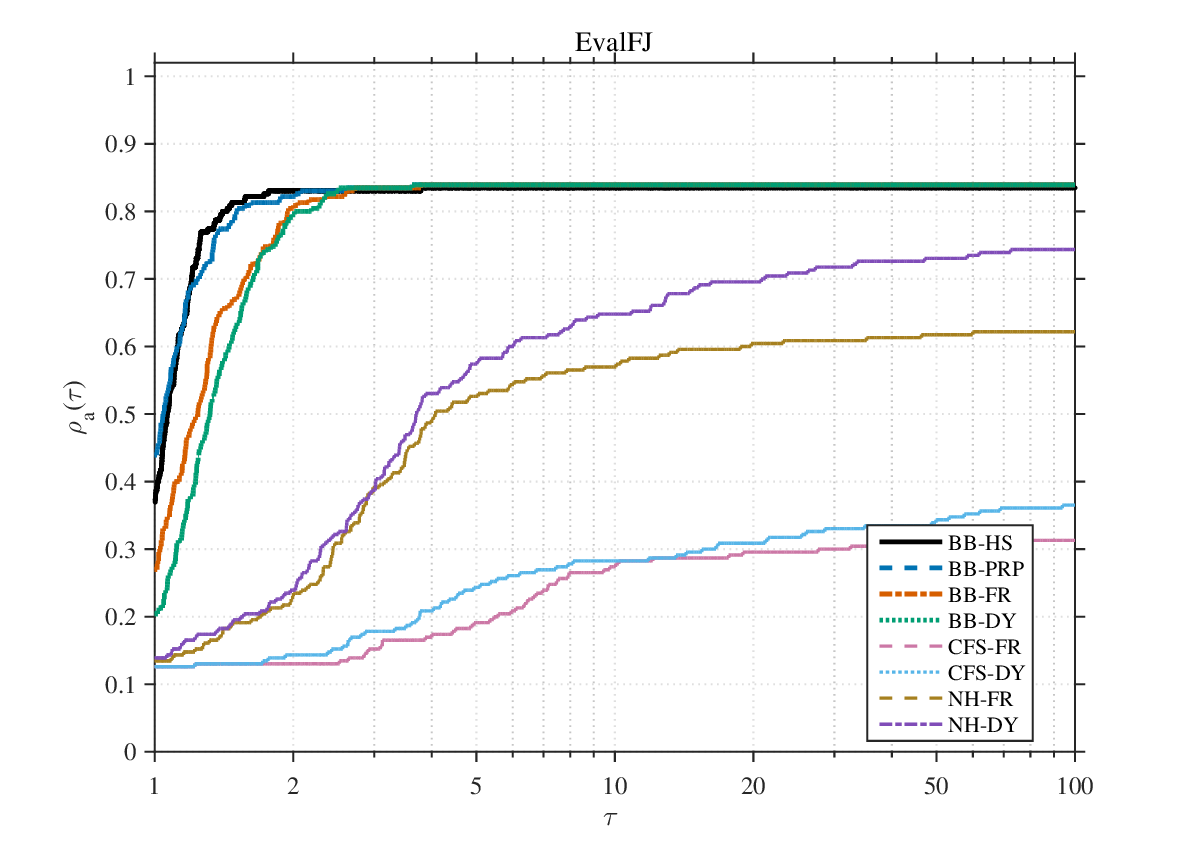}

\caption{Performance profiles of the eight conjugate gradient methods on the common test problems.}
\label{fig:general_profiles}
\end{figure}

It should be emphasized that the computational statistics
in Table~\ref{tab:general_summary} are calculated over
method-dependent sets of successful runs.
Consequently, smaller median computational costs do not
necessarily indicate better performance,
particularly for methods with low success rates.
Figure~\ref{fig:general_profiles} presents the performance
profiles with respect to the six considered computational
and objective-space measures. Performance profiles enable a comparison across all test problems.
The objective-space measures further evaluate the quality of the approximated Pareto front.

To further evaluate the effectiveness of the proposed
methods, we consider the ill-conditioned quadratic
problems described above.
The numerical results are summarized in
Table~\ref{tab:ill_summary}.
As shown in Table~\ref{tab:ill_summary}, the success
rates generally decrease relative to those obtained
on the common test  problems, reflecting the
increased difficulty of these problems.
Nevertheless, all four proposed methods achieve
higher success rates than the comparison methods.
In particular, BB-HS achieves the highest success
rate of $64.44\%$, followed by BB-PRP, BB-FR and
BB-DY.
The success rates of the proposed methods range
from $58.89\%$ to $64.44\%$, whereas those of
their unit-scale counterparts range from $36.67\%$
to $48.89\%$.
Moreover, BB-SD requires a median of 528 iterations
over its successful runs, while the corresponding
values for the proposed methods range from 121 to
139.
The proposed methods also require substantially
fewer joint objective function and gradient evaluations
than BB-SD and their unit-scale counterparts.
These observations, together with the paired
comparisons in Table~\ref{tab:ablation}, indicate
that combining componentwise BB scaling with
regularized conjugate directions is beneficial
for the considered ill-conditioned problems.

\begin{table}[htbp]
\centering
\caption{Numerical results on the ill-conditioned test
problems.}
\label{tab:ill_summary}
\small
\renewcommand{\arraystretch}{1.12}
\begin{tabular}{lrrrrr}
\toprule
Method & Success & SR (\%) & Iter & EvalFJ & Time (s)\\
\midrule
BB-HS  & 58/90 & 64.44 & 123   & 253.5  & 0.6442\\
BB-PRP & 57/90 & 63.33 & 121   & 253    & 0.6051\\
BB-FR  & 56/90 & 62.22 & 139   & 308    & 0.6922\\
BB-DY  & 53/90 & 58.89 & 132   & 287    & 0.6793\\
\midrule
CFS-FR & 1/90  & 1.11  & 359   & 3811   & 1.0415\\
CFS-DY & 18/90 & 20.00 & 450.5 & 4949.5 & 1.3045\\
NH-FR  & 19/90 & 21.11 & 96    & 643    & 0.2752\\
NH-DY  & 32/90 & 35.56 & 82.5  & 561    & 0.2141\\
\midrule
SD     & 35/90 & 38.89 & 207   & 1409   & 0.5346\\
BB-SD  & 42/90 & 46.67 & 528   & 1095   & 2.6805\\
R-HS   & 44/90 & 48.89 & 115.5 & 723    & 0.3190\\
R-PRP  & 44/90 & 48.89 & 110   & 697    & 0.2961\\
R-FR   & 33/90 & 36.67 & 113   & 778    & 0.3102\\
R-DY   & 35/90 & 38.89 & 122   & 777    & 0.3352\\
\bottomrule
\end{tabular}
\end{table}

In general, the numerical results on both sets of test problems
indicate that the proposed methods achieve higher
success rates than the considered comparison methods.
The paired comparisons further demonstrate that
componentwise BB scaling improves evaluation efficiency,
while incorporating regularized conjugate directions
reduces the computational cost relative to BB-SD.
These improvements are especially evident on ill-conditioned problems.
Among the four proposed variants, BB-HS and BB-PRP
exhibit relatively favorable numerical performance.

\section{Conclusions}
\label{sec:conclusion}

In this paper, we  developed a general
Barzilai-Borwein conjugate gradient framework
for multiobjective optimization on Riemannian
manifolds.
By incorporating componentwise BB scaling into
the direction-finding subproblem and introducing
an adaptive scalar regularization mechanism,
we constructed four conjugate gradient
methods associated with the HS, PRP, FR, and DY
formulas.
The resulting search directions satisfy the
sufficient descent condition and a
relative direction bound.
We  established the  convergence of
the proposed methods and derived a worst-case
iteration complexity bound of
$\mathcal{O}(\varepsilon^{-2})$.
In addition, the sensitivity analysis provides
insight into the influence of the algorithmic
parameters.
Numerical experiments on sphere and Stiefel
manifolds indicate that the proposed methods
are competitive with the considered comparison
methods.
The comparisons show that componentwise
BB scaling improves evaluation efficiency,
while incorporating regularized conjugate
directions reduces computational costs relative
to the BB descent method.
These benefits are especially evident on ill-conditioned problems.
Among the four proposed variants, BB-HS and
BB-PRP exhibit relatively favorable numerical
performance.
Finally, it is worth noting that the proposed
framework is not restricted to the four conjugate
gradient parameters considered in this paper
and can be extended to other existing parameters.

\section*{Acknowledgments}

This work was supported by  the National Natural
Science Foundation of China (No. 12471299, 12071379), the Fundamental Research Funds for the Central Universities (No. SWU-KF26001, SWU-KT25018),
 the Natural Science Foundation of Chongqing (No.CSTB2025NSCQ-GPX0529) and Research Project on Education and Teaching Reform of Southwest University  (2025JY004).
 Y. Lv was supported by  the National Natural
Science Foundation of China (No. 12271061). The research of Jen-Chih Yao was supported by the Grant MOST (No. 111-2115-M-039-001-MY2).

\vskip3mm
\noindent{\bf Author contributions}\rm

All authors contributed equally to this article.

\vskip3mm
\noindent{\bf Competing interests}\rm

The authors declare that they have no conflict of interest.

\end{document}